\documentclass[12pt,reqno]{amsart}
\usepackage{fullpage}
\usepackage{times}
\usepackage{colonequals}
\usepackage{amsmath,amssymb,amsthm,url}
\usepackage[dvipsnames]{xcolor}  
\usepackage[utf8]{inputenc}
\usepackage[english]{babel}
\usepackage[alphabetic]{amsrefs}
\usepackage{bbm}
\usepackage{enumerate}
\usepackage{tikz}
\usetikzlibrary{arrows.meta}
\usetikzlibrary{decorations.markings} 
\usepackage{circuitikz} 
\usepackage{graphicx}
\usepackage{mathrsfs}
\usepackage[colorlinks=true, pdfstartview=FitH, linkcolor=blue, citecolor=blue, urlcolor=blue]{hyperref}

\newtheorem{thm}{Theorem}[section]
\newtheorem{lem}[thm]{Lemma}
\newtheorem{prop}[thm]{Proposition}
\newtheorem{cor}[thm]{Corollary}

\theoremstyle{definition}
\newtheorem{defn}[thm]{Definition}
\newtheorem{question}[thm]{Question}
\newtheorem{prob}[thm]{Problem}
\newtheorem{rmk}[thm]{Remark}
\newtheorem{ex}[thm]{Example}

\numberwithin{equation}{section}
\numberwithin{figure}{section}

\newcommand{\Zp}{\mathbb{Z}^+}

\newcommand{\din}[1]{d^-_{#1}}
\newcommand{\dout}[1]{d^+_{#1}}

\tikzstyle{dot}=[circle, fill, inner sep=1.5pt]

\tikzset{
  mid arrow/.style={
    -, 
    postaction={
      decorate,
      decoration={
        markings,
        mark=at position 0.5 with {\arrow[scale=2]{>}}
      }
    }
  },
  mid arrow reversed/.style={
    -, 
    postaction={
      decorate,
      decoration={
        markings,
        mark=at position 0.5 with {\arrow[scale=2]{<}}
      }
    }
  }
}

\newcommand{\asc}{\operatorname{asc}}
\newcommand{\des}{\operatorname{des}}

\newcommand{\G}{\overrightarrow{G}}

\newcommand{\C}{O}

\newcommand{\QSym}{\operatorname{QSym}}
\newcommand{\Sym}{\operatorname{Sym}}
\newcommand{\cqfh}[1]{X_{#1}( \mathbf{x}, q)}
\newcommand{\cqf}{\cqfh{\G}}

\newcommand{\rev}{\mathrm{rev}}
\newcommand{\Gplus}[1]{\G^{\raisebox{.5pt}{\textcircled{\raisebox{-.9pt} {$#1$}}}}}

\newcommand{\cycle}{\textup{cycle}}
\newcommand{\reflect}{\textup{reflect}}

\allowdisplaybreaks

\AtBeginDocument{\def\MR#1{}}

\usepackage[normalem]{ulem} 

\title[Symmetry of the CQF]{Symmetry of the chromatic quasisymmetric function for oriented graphs I: symmetric families}

\author{Shamil Asgarli}
\address{Department of Mathematics \& Computer Science \\ Santa Clara University \\ Santa Clara, CA 95053, USA}
\email{sasgarli@scu.edu}

\author{Jinting Liang}
\address{Department of Mathematics \\ University of British Columbia \\ Vancouver, BC V6T 1Z2, Canada}
\email{liangj@math.ubc.ca}

\author{Peter R.~W.~McNamara}
\address{Department of Mathematics \& Statistics \\ Bucknell University \\ Lewisburg, PA 17837, USA} 
\email{peter.mcnamara@bucknell.edu}

\author{Stephanie van Willigenburg}
\address{Department of Mathematics \\ University of British Columbia \\ Vancouver, BC V6T 1Z2, Canada}
\email{steph@math.ubc.ca}

\author{Tamsen Whitehead McGinley}
\address{Department of Mathematics \& Computer Science \\ Santa Clara University \\ Santa Clara, CA 95053, USA}
\email{tmcginley@scu.edu}

\subjclass[2020]{Primary 05E05, 05C15; Secondary 05C20, 05C31} \keywords{Chromatic quasisymmetric function, oriented graph, graph colorings, ascents}

\begin{document}

\begin{abstract}
A substantial open problem is to classify when the chromatic quasisymmetric function of a labeled graph, or equivalently an acyclic oriented graph, is symmetric. We investigate the chromatic quasisymmetric functions of general oriented graphs, and call a graph \emph{symmetric} when this function is symmetric. We construct several families of symmetric oriented graphs, including wedges of directed cycles, chorded cycles, and certain extended chorded cycles. We also classify the symmetric acyclic orientations whose underlying graphs are unicyclic.
\end{abstract}

\maketitle

\tableofcontents

\section{Introduction}\label{sec:intro}

The chromatic quasisymmetric function of a labeled graph was introduced by Shareshian and Wachs \cite{SW16} in 2016 as a quasisymmetric refinement of the chromatic symmetric function of a graph, introduced by Stanley in 1995 \cite{Stan95}. The motivation of Shareshian and Wachs was to provide a tool to resolve the 1993 Stanley--Stembridge conjecture \cite{StanStem} that, in its most well-known form, conjectured that the chromatic symmetric function of a unit interval graph is \emph{$e$-positive}, that is, a positive linear combination of elementary symmetric functions. They then refined this to conjecture that the chromatic quasisymmetric function of a naturally labeled unit interval graph is $e$-positive. These quasisymmetric refinements were significant for two reasons. First, proving the Shareshian--Wachs $e$-positivity conjecture would immediately imply the Stanley--Stembridge conjecture, and second, quasisymmetric refinements of symmetric functions were known to be successful in resolving other key conjectures, such as the shuffle conjecture \cite{CM17}. 

Recently three different proofs for the Stanley--Stembridge conjecture were announced \cites{H24, Gr+25, Vai26}, each of which used the chromatic quasisymmetric function in some way. Meanwhile a proof for the Shareshian--Wachs $e$-positivity conjecture was recently announced by OpenAI \cite{OpenAI26}.  Moreover, the study of chromatic quasisymmetric functions flourished through the resolution of special cases, such as in \cites{ChoHuh, HuhNamYoo}, their connections to Hessenberg varieties \cites{SW12, G16, BC18, ChoHuh, MM, CHL20} and LLT polynomials \cites{AP18, HuhNamYoo}, and their generalizations \cites{Whi21, CK26}, in particular to oriented graphs \cites{Ell17, AP18, GPS24, AAESvWW25}. The interested reader can discover more of this fascinating story, including other connections to, and variants of, the chromatic quasisymmetric function from the excellent resource \cite{Per}.

\begin{figure}[htbp]
\begin{tikzpicture}[
  scale=.8, 
  transform shape, 
  baseline=(current bounding box.center), 
  vertex_style/.style={circle, draw, fill=gray!10, minimum size=0.45cm, inner sep=0pt},
  arrow_style/.style={-{Stealth[length=3.0mm, width=2mm]}, thick}
]
\begin{scope}
  \node[vertex_style] (v1) at (0,0) {};
  \node[vertex_style] (v2) at (2,0) {};
  \node[vertex_style] (v3) at (1,1.732) {};
  \node[vertex_style] (v4) at (-2,-1.732) {};
  \node[vertex_style] (v5) at (0,-1.732) {};
  \node[vertex_style] (v6) at (2,-1.732) {};
  \node[vertex_style] (v7) at (4,-1.732) {};
  \path[arrow_style] (v2) edge (v1);
  \path[arrow_style] (v1) edge (v3);
  \path[arrow_style] (v3) edge (v2);
  \path[arrow_style] (v2) edge (v5);
  \path[arrow_style] (v5) edge (v4);
  \path[arrow_style] (v4) edge (v1);
  \path[arrow_style] (v1) edge (v6);
  \path[arrow_style] (v6) edge (v7);
  \path[arrow_style] (v7) edge (v2);
\end{scope}
\begin{scope}[xshift=20em]
  \node[vertex_style] (v1) at (0,0) {};
  \node[vertex_style] (v2) at (2,0) {};
  \node[vertex_style] (v3) at (1,1.732) {};
  \node[vertex_style] (v4) at (-1,-1.732) {};
  \node[vertex_style] (v5) at (3,-1.732) {};
  \path[arrow_style] (v1) edge (v2);
  \path[arrow_style] (v1) edge (v3);
  \path[arrow_style] (v3) edge (v2);
  \path[arrow_style] (v4) edge (v1);
  \path[arrow_style] (v2) edge (v4);
  \path[arrow_style] (v5) edge (v1);
  \path[arrow_style] (v2) edge (v5);
\end{scope}
\end{tikzpicture}
\caption{Graphs with symmetric chromatic quasisymmetric functions that are $s$-positive but not $e$-positive (left) and not $s$-positive (right).}
\label{fig:symm_note_nots}
\end{figure}
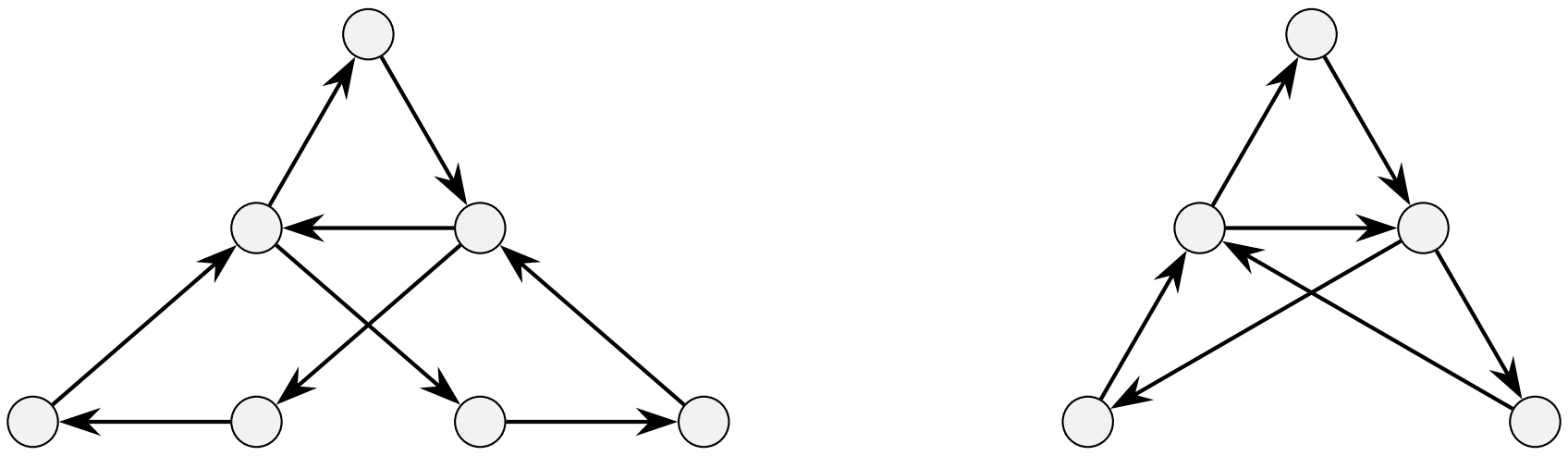

Although a proof of the Shareshian--Wachs $e$-positivity conjecture has been proposed, the problem of classifying which labeled graphs have an $e$-positive chromatic quasisymmetric function remains. A first step towards this is to classify which labeled graphs have a symmetric chromatic quasisymmetric function. The same problems can be posed more generally in terms of oriented graphs.
\begin{prob}\label{prob:direpos}
    Classify which oriented graphs have an $e$-positive chromatic quasisymmetric function.
\end{prob}
A first step towards this is the following.
\begin{prob}\label{prob:dirsymm}
    Classify which oriented graphs have a symmetric chromatic quasisymmetric function.
\end{prob}
Note that symmetry does not imply $e$-positivity, nor the weaker property of $s$-positivity, that is, a positive linear combination of Schur functions. See Figure~\ref{fig:symm_note_nots} for two examples.

A particularly important special case is when the oriented graph is acyclic, that is, does not contain a directed cycle.
\begin{prob}\label{prob:diracyclic}
    Classify which acyclic oriented graphs have a symmetric chromatic quasisymmetric function. Then classify which acyclic oriented graphs have an $e$-positive chromatic quasisymmetric function.
\end{prob}

This is important because every labeled graph can be naturally associated with an acyclic oriented graph \cite{Ell17}, and hence resolving Problem~\ref{prob:diracyclic} will immediately resolve the labeled graph case.

For the question of symmetry, certain cases have already been resolved: proper circular arc digraphs (which include directed cycles) \cites{Ell17, AP18}, mixed mountain graphs \cite{GPS24}, and naturally oriented unit interval graphs \cite{SW16} all have symmetric chromatic quasisymmetric functions. Furthermore, a complete classification exists for paths \cite{AAESvWW25}, trees \cite{GPS24} and acyclic oriented cycles \cite{GPS24}. Gillespie, Pappe and Salois \cite{GPS24} also ask the following for labeled graphs, and more generally it can be asked for oriented graphs.
\begin{question}\label{q:GPS}
    Are there more families of graphs that have a symmetric chromatic quasisymmetric function?
\end{question}

From now on, we call an oriented graph \emph{symmetric} if its chromatic quasisymmetric function is symmetric. This usage differs from the standard notion of symmetry involving
automorphisms (such as arc-transitive or vertex-transitive graphs).

In this paper, we construct new families of symmetric oriented graphs, answering Question~\ref{q:GPS} in the affirmative for oriented graphs, and classify the acyclic examples whose underlying graphs are unicyclic, hence answering Question~\ref{q:GPS} in the negative for labeled unicyclic graphs. Three such results, including the classification, are highlighted below.

Given a collection of directed cycles, their \emph{wedge} is obtained by identifying one vertex from each cycle into a single common vertex.

\begin{thm}\label{thm:intro:wedge-cycles}
Every wedge of one or more directed cycles is symmetric.
\end{thm}

The involution behind Theorem~\ref{thm:intro:wedge-cycles} also lets us build upon the symmetric graphs covered by Ellzey's criterion \cite{Ell17}, namely graphs in which the in-neighbors of each vertex are pairwise adjacent, as are its out-neighbors (see Subsection~\ref{subsec:ellzey}). For such a graph $\G$ and any $k\geq 3$, attaching a directed $k$-cycle at every vertex of $\G$ produces a symmetric graph, the \emph{$k$-cycle ornamentation} of $\G$ (Theorem~\ref{thm:ornamentation}).

A \emph{chorded cycle} is obtained from a directed cycle by adding a directed edge between two nonadjacent vertices.

\begin{thm}\label{thm:intro:cycle-chord}
Every chorded cycle is symmetric.
\end{thm}

Recall that an undirected graph is \emph{unicyclic} if it is connected and has exactly one cycle. The following result classifies the symmetric acyclic orientations of unicyclic graphs.

\begin{thm}\label{thm:intro:acyclic-unicyclic}
Let $\G$ be an acyclic oriented graph whose underlying graph is unicyclic. Then $\G$ is symmetric if and only if one of the following holds:
\begin{enumerate}
\item the underlying graph is a cycle, and its orientation is obtained
from a directed cycle by reversing one edge;
\item $\G$ consists of a transitively oriented triangle
$u\to w\to v$, $u\to v$, together with a possibly trivial directed path
ending at $u$ and a possibly trivial directed path starting at $v$.
\end{enumerate}
\end{thm}

Observe that since the chromatic quasisymmetric function of every labeled graph is equal to that of its associated acyclic oriented graph, the above theorem immediately classifies the labeled unicyclic graphs whose chromatic quasisymmetric function is symmetric.

The remainder of our paper is structured as follows. In Section~\ref{sec:prelim} we review the necessary background and tools we require. Then in Section~\ref{sec:first_examples} we show that there exist symmetric families that contain directed cycles as induced subgraphs, in particular proving Theorem~\ref{thm:intro:wedge-cycles} in Subsection~\ref{subsec:wedge_of_cycles} and the result on $k$-cycle ornamentations in Subsection~\ref{subsec:ornamentation}. Section~\ref{sec:families} is devoted to proving Theorem~\ref{thm:intro:cycle-chord} by first establishing some key lemmas in Subsection~\ref{subsec:chorded_cycles_lemmas} and then dedicating Subsection~\ref{subsec:chorded_cycles} to the proof, before proving that certain extended chorded cycles are symmetric in Subsection~\ref{subsec:extended_chorded}. Proving Theorem~\ref{thm:intro:acyclic-unicyclic} is the goal of Section~\ref{sec:unicycle} before we conclude with further avenues in Section~\ref{sec:open_questions}.

Our companion paper \cite{As+26b} investigates necessary conditions for $\G$ to be symmetric.

\section{Background}\label{sec:prelim}

\subsection{Fundamental definitions}\label{subsec:defs}

An \emph{oriented graph} $\G=(V,E)$ is a finite directed graph with no loops such that for any distinct vertices $u,v\in V$, at most one of $(u,v)$ and $(v,u)$ lies in $E$. We write $n=|V|$. In subsequent sections, we often suppress the word ``oriented'' when referring to $\G$. 

The \emph{underlying graph} of $\G$, denoted $G$, is the simple graph obtained by ignoring the directions on the edges. The oriented graph $\G$ is \emph{(weakly) connected} if $G$ is connected. We say that $\G$ \emph{has a claw} if $G$ contains $K_{1,3}$ as an induced subgraph, and is \emph{claw-free} otherwise. For $v\in V$, we write $\dout{v}$ and $\din{v}$ for the outdegree and indegree of $v$ in $\G$. 

A coloring $\kappa\colon V\to\Zp$ is \emph{proper} if adjacent vertices are always assigned distinct colors. We denote the set of proper colorings of $\G$ by $\mathcal{C}(\G)$. Since we only consider proper colorings, we omit the adjective ``proper'' from this point on, except when needed for emphasis.

For a coloring $\kappa$ and $i\in\Zp$, we write $c_i(\kappa)$ for the number of vertices colored $i$. The finite sequence $\bigl(c_1(\kappa),c_2(\kappa),\dots,c_t(\kappa)\bigr)$, where $t=\max\{\kappa(v):v\in V\}$, is called the \emph{content} of $\kappa$. We say that a directed edge $e=(u, v)$ is an \emph{ascent} if $\kappa(u)<\kappa(v)$, and we denote the number of ascents of $\kappa$ by $\asc(\kappa)$. Similarly, we say that $e$ is a \emph{descent} if $\kappa(u)>\kappa(v)$, and denote the number of descents of $\kappa$ by $\des(\kappa)$.

We also need  some background on $\QSym$, the ring of quasisymmetric functions over $\mathbb{Q}$ in commuting variables $\mathbf{x}=(x_1,x_2,\dots)$. For a composition $\alpha=(\alpha_1,\ldots,\alpha_\ell)$, the \emph{monomial quasisymmetric function} is
\[
M_\alpha \;=\; \sum_{1\le i_1<\cdots<i_\ell} x_{i_1}^{\alpha_1}\cdots x_{i_\ell}^{\alpha_\ell}.
\]
The set $\{M_\alpha\}_{\alpha}$ is a basis of $\QSym$. The subring $\Sym\subseteq\QSym$ consists of those elements invariant under permuting the variables, and is spanned by all monomial symmetric functions, where, for a partition $\lambda = (\lambda_1,\ldots,\lambda_\ell)$, the \emph{monomial symmetric function} is 
\[
m_\lambda = \sum _\alpha M_\alpha\,,
\]with the sum over all $\alpha$ that have the same multiset of parts as $\lambda$. A quasisymmetric function lies in $\Sym$ if and only if the coefficient of $M_\alpha$ depends only on the underlying partition obtained by rearranging the parts of $\alpha$. 

We are now ready to connect oriented graphs and quasisymmetric functions by defining our main object of study.  The \emph{chromatic quasisymmetric function} (CQF) of $\G$ is defined by:
\[
\cqf=\sum_{\kappa\in \mathcal{C}(\G)} q^{\asc(\kappa)} \prod_{v\in V} x_{\kappa(v)}.
\]

Observe that $\cqf \in \QSym[q]$, that is, it can be viewed as a polynomial in $q$ with coefficients in $\QSym$. We also consider $\cqf$ expanded in the $\{M_\alpha\}_\alpha$ basis, with the coefficients then polynomials in $q$. Note that a coloring $\kappa$ contributes the monomial $q^{\asc(\kappa)} x_{1}^{c_1(\kappa)} \cdots x_t^{c_t(\kappa)}$ to $X_{\G}(\mathbf{x},q)$. In particular, $\kappa$ contributes to $M_\alpha$ if and only if its content with any $0$s removed equals $\alpha$.  Therefore, we can restrict our attention to those colorings contributing to the natural leading term of $M_\alpha$, that is, all colorings with content $(\alpha_1,\ldots,\alpha_\ell)$. Hence from now on we only consider contents that are compositions of $n$, that is, every $c_i(\kappa)>0$.

\begin{ex}\label{ex:CQF}
Let $\G$ be the graph $v_1 \rightarrow v_2 \leftarrow v_3$. Under the restriction just mentioned, there are eight colorings, given in the following table.
\[
\begin{array}{ccc|c}
\kappa(v_1) & \kappa(v_2) & \kappa(v_3) & \asc(\kappa) \\ \hline
1 & 2 & 3 & 1 \\
1 & 3 & 2 & 2 \\
2 & 1 & 3 & 0 \\
2 & 3 & 1 & 2 \\
3 & 1 & 2 & 0 \\
3 & 2 & 1 & 1 \\
1 & 2 & 1 & 2 \\
2 & 1 & 2 & 0\\
\end{array}
\]
This yields 
\[
X_{\G}(\mathbf{x},q) = (2 + 2q + 2q^2)M_{(1,1,1)} + q^2 M_{(2,1)} + M_{(1,2)}.
\]
If we instead direct $v_2 \to v_3$, we get 
\[
X_{\G}(\mathbf{x},q) = (1 + 4q + q^2)M_{(1,1,1)} + q M_{(2,1)} + q M_{(1,2)} = (1 + 4q + q^2)m_{(1,1,1)} + q m_{(2,1)}.
\]
\end{ex}

This brings us to our main property of interest.

\begin{defn}
We call an oriented graph $\G$ \emph{symmetric} if $X_{\G}(\mathbf{x},q)\in \Sym[q]$.
\end{defn}

 By definition, a graph $\G$ is symmetric if, in its CQF, the coefficient of each power of $q$, which is an element of $\QSym$, is in fact in $\Sym$.  Equivalently, in the expansion of its CQF in the monomial quasisymmetric basis, the terms $M_{\alpha}$ and $M_{\beta}$ have equal coefficient polynomials (in $q$) for \emph{every} pair of compositions $\alpha$ and $\beta$ that are rearrangements of one another.  Observe that the second of the CQFs in Example~\ref{ex:CQF} is symmetric but the first is not.  

The rest of this section is a collection of previously known results that we need.

\subsection{Restricting to connected graphs}\label{subsec:prior}

The number of graphs we need to consider when studying symmetry is greatly reduced by the following beautiful theorem of Gillespie, Pappe and Salois.

\begin{thm}\label{thm:connected_reduction}\cite{GPS24}*{Theorem 1.4}
Suppose $f$ and $g$ are nonzero quasisymmetric functions in countably infinitely
many variables and $f\cdot g$ is symmetric. Then both $f$ and $g$ are symmetric. 
 \end{thm}
Also, CQFs are multiplicative across the disjoint union of oriented graphs \cite{Ell17}*{Proposition 2.2}, and hence we immediately get the oriented graph analogue of \cite{GPS24}*{Corollary 3.5}.

\begin{cor}\label{cor:disjoint_symmetry}
An oriented graph $\G = \G_1 \cup \G _2 \cup \cdots \cup \G _k$ is symmetric if and only if each of its connected components $\G _1 , \G _2 , \ldots ,\G _k$ is symmetric.
 \end{cor}

Consequently, we can restrict our attention to connected graphs.  

\subsection{Edge-reversal preserves symmetry}

 Let $\G^{\rev}$ be $\G$ with the direction of every edge reversed, that is, $(u,v)$ is an edge of $\G$ if and only if $(v,u)$ is an edge of  $\G ^{\rev}$.

For any graph $\G$, reversing the direction of every edge while fixing the coloring changes every ascent edge to a descent edge and vice versa. As a result,
\begin{equation}\label{eq:CQF-of-reverse}
X_{\G^{\rev}}(\mathbf{x},q) = \sum_{\kappa \in \mathcal{C}(\G^{\rev})} q^{\asc(\kappa)} \prod_{v\in V} x_{\kappa(v)} =  \sum_{\kappa \in \mathcal{C}(\G)} q^{\des(\kappa)} \prod_{v\in V} x_{\kappa(v)}.
\end{equation}
When $\G$ is symmetric, \cite{SW16}*{Corollary~2.7} shows that the latter sum also equals $\cqf$ (they work with labeled graphs but their proof works equally well for oriented graphs), from which we immediately deduce the following.
 
\begin{prop} \label{prop:rev_is_sym} If $\G$ is symmetric, then $$X_{\G^{\rev}}(\mathbf{x},q) = X_{\G}(\mathbf{x},q).$$
Consequently, $\G$ is symmetric if and only if $\G^{\rev}$ is symmetric.
\end{prop}

\subsection{Shareshian--Wachs involution}\label{subsec:involution}

Several of our proofs involve applying involutions to colorings. We now define a particularly useful involution $\psi_i$, which extends one from Shareshian and Wachs~{\cite{SW16}*{Proof of Theorem~4.5}}.

Consider a graph $\G$ and a coloring $\kappa$ on $\G$.  First, $\psi_i(\kappa)$ equals $\kappa$ for all colors other than  $i$ and $i+1$.  Let $\G_{i,i+1}$ denote the subgraph of $\G$ induced by the vertices colored $i$ or $i+1$.  There are two cases.
\begin{enumerate}
    \item For each connected component of $\G_{i,i+1}$ that is a directed path $v_1 \to v_2 \to \cdots \to v_j$ with $j$ even, $\psi_i(\kappa)$ leaves the coloring of the component unchanged.
    \item  For any other connected component of $\G_{i,i+1}$,  we obtain $\psi_i(\kappa)$ from $\kappa$ by swapping the colors $i$ and $i+1$.
\end{enumerate}

The resulting coloring $\psi_i(\kappa)$ is still a proper coloring. Moreover, it exchanges the number of occurrences of the color $i$ with the number of occurrences of the color $i+1$. 

Shareshian and Wachs considered the case in which every connected component of $\G_{i,i+1}$ is a directed path.
If this path falls into Case (1), then $\psi_i$ trivially preserves the ascent statistic.  Otherwise, we have a directed path $v_1 \to v_2 \to \cdots \to v_j$ with $j$ odd, and we apply Case (2).  Even though the edges that are ascents/descents all change, observe that $\psi_i$ preserves the ascent statistic in this case too. Exactly the same reasoning applies to a directed cycle with an even number of vertices.   So when every connected component of $\G_{i,i+1}$ is a directed cycle with an even number of vertices or a directed path, we say that $\psi_i$ is \emph{ascent-preserving}, meaning that it preserves the number of ascents. 

In general, however, $\psi_i$ need not preserve the ascent statistic.

\subsection{Ellzey's criterion}\label{subsec:ellzey}

We now state the symmetry criterion discovered by Ellzey \cite{Ell17} in the form used throughout this paper.

\begin{defn}\label{defn:triples}
An induced subgraph of $\G$ of the form $u \rightarrow v \leftarrow w$  (resp. $u \leftarrow v \rightarrow w$) is called an \emph{incoming triple} (resp. \emph{outgoing triple}). In both cases, the triple is \emph{centered} at $v$.
\end{defn}

In the notation in \cite{Ell17}, incoming (resp.\ outgoing) triples are induced copies of $\overrightarrow{K}_{21}$ (resp.\ $\overrightarrow{K}_{12}$), where the center is the unique vertex of indegree $2$ (resp.\ outdegree $2$).  We saw in Example~\ref{ex:CQF} that incoming triples are not symmetric, and outgoing triples are then not symmetric by Proposition~\ref{prop:rev_is_sym}.

\begin{prop}\cite{Ell17}*{Theorem 5.5}\label{prop:ellzey}
If a graph $\G$ has no incoming triples and no outgoing triples, then $\G$ is symmetric.
\end{prop}

We can rephrase this proposition using graph-theoretic terminology. Recall that a \emph{tournament} is an oriented complete graph.  An oriented graph is a \emph{local tournament} if, for every vertex $v$, the set of out-neighbors of $v$ induces a tournament, as does its set of in-neighbors. Because of the ``induced'' condition in Definition~\ref{defn:triples}, we see that a graph has no incoming and outgoing triples if and only if it is a local tournament.  So Ellzey's proposition states that local tournaments are symmetric.

The proof of Proposition~\ref{prop:ellzey} uses the Shareshian--Wachs involution: when there are no incoming or outgoing triples, every connected component of $\G_{i,i+1}$ is a directed cycle with an even number of vertices or a directed path 
{\cite{Ell17}*{Lemma 5.4}}, so $\psi_i$ is ascent-preserving.

\section{First examples}\label{sec:first_examples}

As defined below, \cite{GPS24} introduced mixed mountain graphs and proved they are symmetric.  In fact, they verified that all connected acyclic symmetric graphs with at most 8 vertices are either naturally oriented unit interval graphs or mixed mountains. In this section, we give our first examples showing that allowing cycles leads to new symmetric families.  

\subsection{Tournaments and oriented unit interval graphs}\label{subsec:tours_and_unit_interval}

The symmetry of a tournament is straightforward to verify by the following observation. Note that since all colors must be distinct, the only $M_\alpha$ appearing with a nonzero coefficient in $\cqf$ will be $M_{(1,1, \ldots ,1)}$, which is symmetric. Alternatively, we can observe that any tournament is a local tournament, and hence symmetric by Proposition~\ref{prop:ellzey}. The same reasoning can be used to establish symmetry for some generalized tournaments, known as oriented unit interval graphs, and it is this that we do next.

Recall that a \emph{unit interval graph} $G_\mathcal{C}$ on $n$ vertices can be defined as follows \cite{Stan95}. Choose a collection $\mathcal{C}$ of intervals $I=[i,j]=\{i, i+1, \ldots , j\} \subseteq \{1,2, \ldots , n\}$ such that no interval contains another. Then $G_{\mathcal{C}}$ has vertices labeled $1, 2, \ldots , n$ and an edge between vertices $u,v$ if $u,v \in I$ for some $I\in \mathcal{C}$. For example, let $G_{\mathcal{C}}$ be a graph on 4 vertices. If $\mathcal{C} = \{ [1,4]\}$, then $G_{\mathcal{C}} = K_4$, and if $\mathcal{C} = \{ [1,2], [2,3], [3,4]\}$, then $G_{\mathcal{C}} = P_4$. An \emph{oriented unit interval graph} $\G _{\mathcal{C}}$ is an oriented graph whose underlying graph is $G_{\mathcal{C}}$. To obtain a symmetric $\G_{\mathcal{C}}$, suppose that for every triple of vertices $j \rightarrow i \leftarrow k$ or $j \leftarrow i \rightarrow k$, the vertices $j$ and $k$ belong to the same interval of $\mathcal{C}$. Then $\G_{\mathcal{C}}$ contains no incoming triples or outgoing triples, since the edge between $j$ and $k$ makes the subgraph induced by these three vertices an oriented triangle. Hence it is symmetric by Proposition~\ref{prop:ellzey}.

In particular, it is straightforward to recover \cite{SW16}*{Theorem 4.5}, which shows that $\G_{\mathcal{C}}$ is symmetric under the natural orientation or its reverse, that is, when every edge is directed from the vertex with the lower (resp.\ higher) index to that with the higher (resp.\ lower) index. To see why the natural orientation satisfies the condition above, suppose that $j \rightarrow i \leftarrow k$, with $j<k$. Then $j<k<i$, so any interval containing $j$ and $i$ also contains $k$. A similar argument holds for $j \leftarrow i \rightarrow k$, where now $i<j<k$ and any interval containing $i$ and $k$ also contains $j$. The same argument applies to the reverse orientation.

\subsection{Ski resorts}\label{subsec:skiresorts}

\begin{figure}[htbp]
\begin{tikzpicture}[scale=1.0, thick]
\tikzstyle{every node}=[fill=gray!10, draw, shape=circle, minimum size = 0.3cm, inner sep=2.0pt]
\draw (0,0) node (v1) {};
\draw (0.5,0.866) node (v2) {};
\draw (1,0) node (v3) {};
\draw (1.5, 1) node (v4) {};
\draw (2.5, 1) node (v5) {};
\draw (3,0) node (v6) {};
\draw (3.5, 1) node (v7) {};
\draw (4.5, 1) node (v8) {};
\draw (5,0) node (v9) {};
\draw (5.5,0.866) node (v10) {};
\draw (6,0) node (v11) {};
\draw (v1) -- (v2) -- (v3) -- (v1);
\draw (v3) -- (v4) -- (v5) -- (v6);
\draw (v4) -- (v6);
\draw (v3) -- (v5);
\draw (v6) -- (v7) -- (v8) -- (v9);
\draw (v7) -- (v9);
\draw (v6) -- (v8);
\draw (v9) -- (v10) -- (v11) -- (v9);
\draw (v1) to[out=340, in=200] (v11);
\end{tikzpicture}
\caption{A mixed mountain with $k=3$.  Every edge is directed from left to right.}
\label{fig:mixed_mountain}
\end{figure}
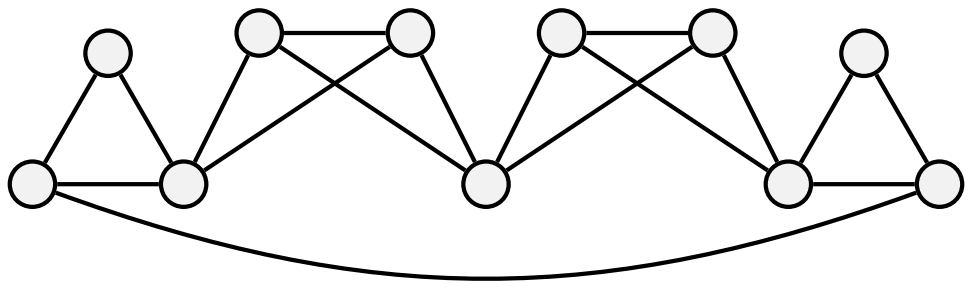

To give another nontrivial application of Proposition~\ref{prop:ellzey}, we
follow \cite{GPS24} by defining a \emph{$k$-mountain} to be a complete $k$-clique, and a
\emph{bottomless $(k+1)$-mountain} to be a $(k+1)$-clique with one edge removed. They restrict their attention to acyclic orientations, so each $k$-mountain has a unique source and a unique sink.  Furthermore, in each bottomless $(k+1)$-mountain, the source and sink are also required to be unique and not adjacent, that is, the removed edge is the one that would have been between them.  For fixed $k$, a \emph{mixed mountain} is formed by identifying the sink of each (bottomless) mountain with the source of the next, and then adding an edge from the first source to the final sink; see Figure~\ref{fig:mixed_mountain} for an example. One of the main results of
\cite{GPS24} is that every mixed mountain is symmetric.

We give the following variation that allows for cycles.
\begin{defn}\label{def:ski_resorts}
Let $\G_1, \ldots, \G_j$ be a sequence of graphs such that each $\G_i$ has a source $u_i$ and a sink $v_i$ and its underlying graph is either a complete graph or is obtained from a complete
graph by deleting the edge $u_i\to v_i$. Consider the following two constructions.
\begin{enumerate}
\item Form an oriented graph $\G$ by identifying $v_i$ with $u_{i+1}$ for $i = 1, \ldots, j-1$. 
\item Form $\G^+$ by adding the edge $v_j \to u_1$ to $\G$.  
\end{enumerate}
\end{defn}

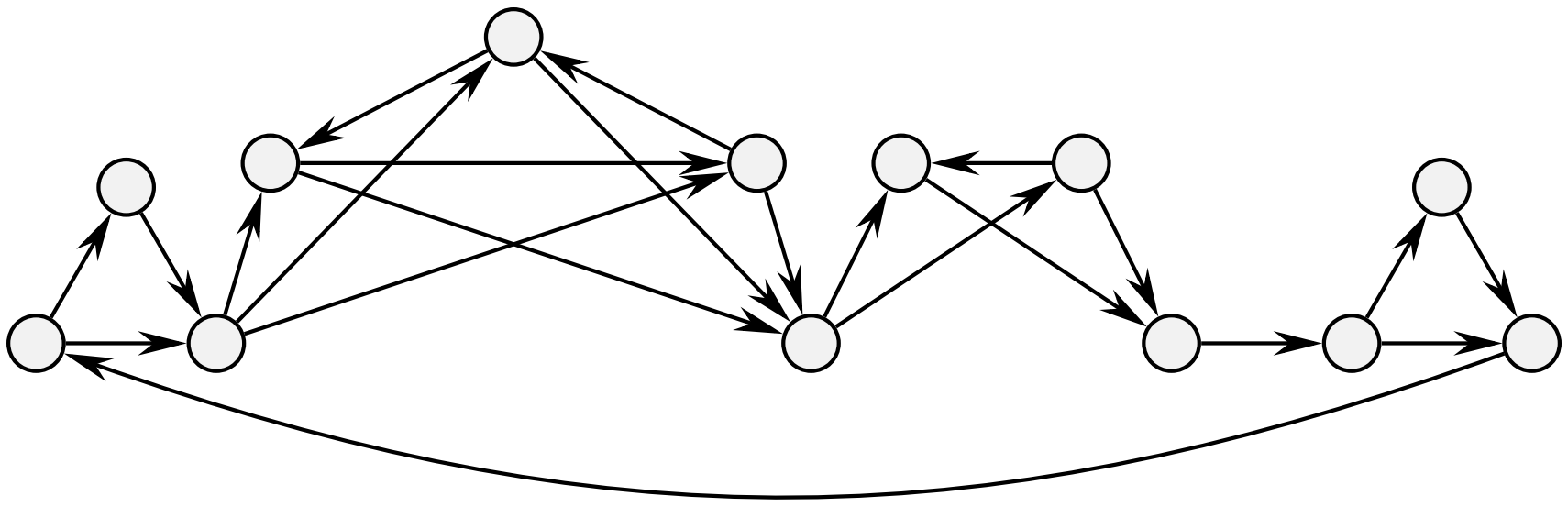
\begin{figure}[htbp]
\begin{tikzpicture}[scale=1.3, >={Stealth[length=10pt, angle'=28]}, thick]
\tikzstyle{every node}=[fill=gray!10, draw, shape=circle, minimum size = 0.4cm, inner sep=2.0pt]
\draw (0,0) node (v1) {};
\draw (0.5,0.866) node (v2) {};
\draw (1,0) node (v3) {};
\draw (1.3, 1) node (v4) {};
\draw (2.65, 1.7) node (v45) {};
\draw (4, 1) node (v5) {};
\draw (4.3,0) node (v6) {};
\draw[->] (v1) -- (v2);
\draw [->] (v2) -- (v3);
\draw[->] (v1) -- (v3);
\draw[->] (v3) -- (v4);
\draw[->] (v3) -- (v45);
\draw[->] (v3) -- (v5);
\draw[->] (v4) -- (v6);
\draw[->] (v45) -- (v6);
\draw[->] (v5) -- (v6);
\draw[->] (v4) -- (v5);
\draw[->] (v5) -- (v45);
\draw[->] (v45) -- (v4);
\draw (4.8, 1) node (v7) {};
\draw (5.8, 1) node (v8) {};
\draw (6.3,0) node (v9) {};
\draw (7.3,0) node (v10) {};
\draw (7.8,0.866) node (v11) {};
\draw (8.3,0) node (v12) {};
\draw[->] (v6) -- (v7);
\draw[->] (v6) -- (v8);
\draw[->] (v8) -- (v7);
\draw[->] (v8) -- (v9);
\draw[->] (v7) -- (v9);
\draw[->] (v9) -- (v10); 
\draw[->] (v10) -- (v11); 
\draw[->] (v10) -- (v12);
\draw[->] (v11) -- (v12);
\draw[->] (v12) to[out=200, in=340] (v1);
\end{tikzpicture}
\caption{A ski resort.}
\label{fig:ski_resort}
\end{figure}

We call these $\G$ and $\G^+$ \emph{ski resorts} because they have edges in various directions (lifts and slopes) and mountains (and bottomless mountains) of various sizes.  See Figure~\ref{fig:ski_resort} for an example of $\G^+$.  Notice that, unlike mixed mountains, we do not need any restrictions on the sizes of the $\G_i$, and they are not necessarily acyclic.  If the $\G_i$ are all acyclic, $\G$ is just an oriented unit interval graph with the natural orientation, and $\G^+$ is a circular indifference digraph, as defined in~\cite{Ell17}.  Another distinction is that in a mixed mountain, the extra edge runs from the first source to the final sink, whereas in a ski resort $\G^+$, the extra edge runs from the final sink back to the first source, forming a directed cycle.

Observe that ski resorts have no incoming or outgoing triples, and so are symmetric by Proposition~\ref{prop:ellzey}.  

\subsection{Wedges of directed cycles}\label{subsec:wedge_of_cycles}

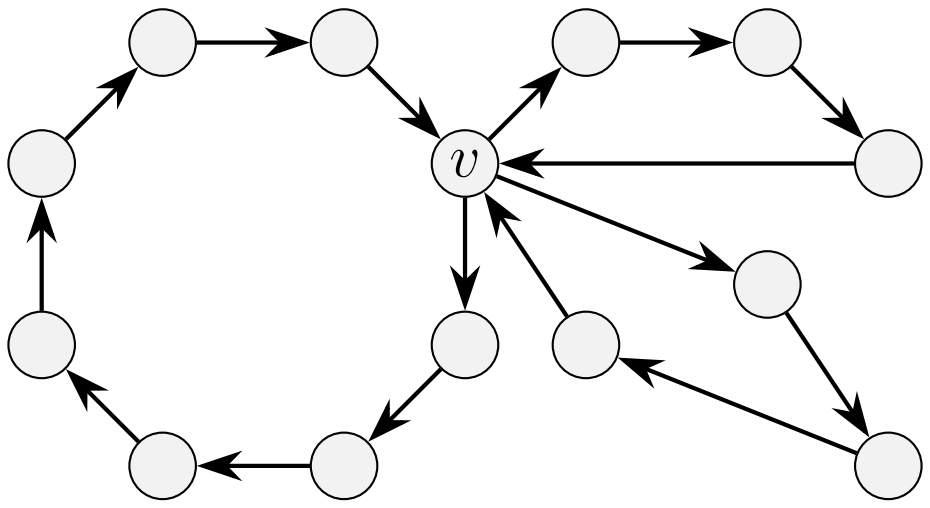
\begin{figure}[htbp]
\begin{tikzpicture}[
  scale=0.8, 
  transform shape, 
  baseline=(current bounding box.center), 
  vertex_style/.style={circle, draw, fill=gray!10, minimum size=0.55cm, inner sep=0pt, font=\scriptsize},
  arrow_style/.style={-{Stealth[length=3.0mm, width=2mm]}, thick}
]
  \node[vertex_style] (w4) at (0,0) {};
  \node[vertex_style] (w5) at (0,1.5) {};
  \node[vertex_style] (w6) at (1,2.5) {};
  \node[vertex_style] (w7) at (2.5,2.5) {};
  \node[vertex_style] (v) at (3.5,1.5) {\large$v$};
  \node[vertex_style] (w1) at (3.5,0) {};
  \node[vertex_style] (w3) at (1,-1) {};
  \node[vertex_style] (w2) at (2.5,-1) {};
  \draw[arrow_style] (v) -- (w1);
  \draw[arrow_style] (w1) -- (w2);
  \draw[arrow_style] (w2) -- (w3);
  \draw[arrow_style] (w3) -- (w4);
  \draw[arrow_style] (w4) -- (w5);
\draw[arrow_style] (w5) -- (w6);
  \draw[arrow_style] (w6) -- (w7);
  \draw[arrow_style] (w7) -- (v);
    \node[vertex_style] (u1) at (4.5,2.5) {};
    \node[vertex_style] (u2) at (6,2.5) {};
    \node[vertex_style] (u3) at (7,1.5) {};
    \draw[arrow_style] (v) -- (u1);
\draw[arrow_style] (u1) -- (u2);
  \draw[arrow_style] (u2) -- (u3);
  \draw[arrow_style] (u3) -- (v);
  \node[vertex_style] (v1) at (6,0.5) {};
  \node[vertex_style] (v2) at (7,-1) {};
  \node[vertex_style] (v3) at (4.5,0) {};
   \draw[arrow_style] (v) -- (v1);
\draw[arrow_style] (v1) -- (v2);
  \draw[arrow_style] (v2) -- (v3);
  \draw[arrow_style] (v3) -- (v);
\end{tikzpicture}
\caption{A wedge of three directed cycles.}
\label{fig:wedge_cycles}
\end{figure}

Recall that a wedge of directed cycles is formed by having a collection of directed cycles all ``wedged'' at the same shared vertex $v$. See Figure~\ref{fig:wedge_cycles} for an example of a wedge of a directed $8$-cycle and two directed $4$-cycles.

Notice that a wedge of two or more directed cycles has incoming and outgoing triples, so its symmetry does not follow from Proposition~\ref{prop:ellzey}.

\begin{figure}[htbp]
\begin{tikzpicture}[
  scale=0.75, 
  transform shape, 
  baseline=(current bounding box.center), 
  vertex_style/.style={circle, draw, fill=gray!10, minimum size=0.55cm, inner sep=0pt, font=\scriptsize},
  arrow_style/.style={-{Stealth[length=3.0mm, width=2mm]}, thick}
]
  \node[vertex_style] (w4) at (0,0) {};
  \node[vertex_style] (w5) at (0,1.5) {};
  \node[vertex_style] (w6) at (1,2.5) {};
  \node[vertex_style] (w7) at (2.5,2.5) {};
  \node[vertex_style] (v) at (3.5,1.5) {\large$v$};
  \node[vertex_style] (w1) at (3.5,0) {};
  \node[vertex_style] (w3) at (1,-1) {};
  \node[vertex_style] (w2) at (2.5,-1) {};
  \draw[arrow_style] (v) -- (w1);
  \draw[arrow_style] (w1) -- (w2);
  \draw[arrow_style] (w2) -- (w3);
  \draw[arrow_style] (w3) -- (w4);
  \draw[arrow_style] (w4) -- (w5);
\draw[arrow_style] (w5) -- (w6);
  \draw[arrow_style] (w6) -- (w7);
  \draw[arrow_style] (w7) -- (v);
    \node[vertex_style] (u1) at (4.5,2.5) {};
    \node[vertex_style] (u2) at (6,2.5) {};
    \node[vertex_style] (u3) at (7,1.5) {};
    \draw[arrow_style] (v) -- (u1);
\draw[arrow_style] (u1) -- (u2);
  \draw[arrow_style] (u2) -- (u3);
  \draw[arrow_style] (u3) -- (v);
  \node[vertex_style] (v1) at (6,0.5) {};
  \node[vertex_style] (v2) at (7,-1) {};
  \node[vertex_style] (v3) at (4.5,0) {};
   \draw[arrow_style] (v) -- (v1);
\draw[arrow_style] (v1) -- (v2);
  \draw[arrow_style] (v2) -- (v3);
  \draw[arrow_style] (v3) -- (v);
\draw (2.85,1.5) node {\textcolor{purple}{\large\textbf{2}}};
\draw (2.85,0) node {\textcolor{purple}{\large\textbf{3}}};
\draw (2.5,-1.65) node {\textcolor{blue}{\large\textbf{1}}};
\draw (1,-1.65) node {\textcolor{blue}{\large\textbf{5}}};
\draw (-0.65,0) node {\textcolor{purple}{\large\textbf{2}}};
\draw (-0.65,1.5) node {\textcolor{blue}{\large\textbf{4}}};
\draw (1,3.15) node {\textcolor{purple}{\large\textbf{2}}};
\draw (2.5,3.15) node {\textcolor{purple}{\large\textbf{3}}};
\draw (4.5,3.15) node {\textcolor{purple}{\large\textbf{3}}};
\draw (6,3.15) node {\textcolor{purple}{\large\textbf{2}}};
\draw (7.5,1.5) node {\textcolor{purple}{\large\textbf{3}}};
\draw (6.5,0.5) node {\textcolor{purple}{\large\textbf{3}}};
\draw (7.5,-1) node {\textcolor{purple}{\large\textbf{2}}};
\draw (4.6,-.6) node
{\textcolor{blue}{\large\textbf{6}}};
\draw[arrow_style] (8,0.3) -- (10,0.3);
\draw (9,0.8) node {\large $\phi_2$};
\end{tikzpicture}
\
\begin{tikzpicture}[
  scale=0.75, 
  transform shape, 
  baseline=(current bounding box.center), 
  vertex_style/.style={circle, draw, fill=gray!10, minimum size=0.55cm, inner sep=0pt, font=\scriptsize},
  arrow_style/.style={-{Stealth[length=3.0mm, width=2mm]}, thick}
]
  \node[vertex_style] (w4) at (0,0) {};
  \node[vertex_style] (w5) at (0,1.5) {};
  \node[vertex_style] (w6) at (1,2.5) {};
  \node[vertex_style] (w7) at (2.5,2.5) {};
  \node[vertex_style] (v) at (3.5,1.5) {\large$v$};
  \node[vertex_style] (w1) at (3.5,0) {};
  \node[vertex_style] (w3) at (1,-1) {};
  \node[vertex_style] (w2) at (2.5,-1) {};
  \draw[arrow_style] (v) -- (w1);
  \draw[arrow_style] (w1) -- (w2);
  \draw[arrow_style] (w2) -- (w3);
  \draw[arrow_style] (w3) -- (w4);
  \draw[arrow_style] (w4) -- (w5);
\draw[arrow_style] (w5) -- (w6);
  \draw[arrow_style] (w6) -- (w7);
  \draw[arrow_style] (w7) -- (v);
    \node[vertex_style] (u1) at (4.5,2.5) {};
    \node[vertex_style] (u2) at (6,2.5) {};
    \node[vertex_style] (u3) at (7,1.5) {};
    \draw[arrow_style] (v) -- (u1);
\draw[arrow_style] (u1) -- (u2);
  \draw[arrow_style] (u2) -- (u3);
  \draw[arrow_style] (u3) -- (v);
  \node[vertex_style] (v1) at (6,0.5) {};
  \node[vertex_style] (v2) at (7,-1) {};
  \node[vertex_style] (v3) at (4.5,0) {};
   \draw[arrow_style] (v) -- (v1);
\draw[arrow_style] (v1) -- (v2);
  \draw[arrow_style] (v2) -- (v3);
  \draw[arrow_style] (v3) -- (v);
\draw (2.85,1.5) node {\textcolor{purple}{\large\textbf{3}}};
\draw (2.85,0) node {\textcolor{blue}{\large\textbf{1}}};
\draw (2.5,-1.65) node {\textcolor{blue}{\large\textbf{5}}};
\draw (1,-1.65) node {\textcolor{purple}{\large\textbf{3}}};
\draw (-0.65,0) node {\textcolor{blue}{\large\textbf{4}}};
\draw (-0.65,1.5) node {\textcolor{purple}{\large\textbf{2}}};
\draw (1,3.15) node {\textcolor{purple}{\large\textbf{3}}};
\draw (2.5,3.15) node {\textcolor{purple}{\large\textbf{2}}};
\draw (4.5,3.15) node {\textcolor{purple}{\large\textbf{2}}};
\draw (6,3.15) node {\textcolor{purple}{\large\textbf{3}}};
\draw (7.5,1.5) node {\textcolor{purple}{\large\textbf{2}}};
\draw (6.5,0.5) node {\textcolor{purple}{\large\textbf{2}}};
\draw (7.5,-1) node {\textcolor{purple}{\large\textbf{3}}};
\draw (4.6,-.6) node
{\textcolor{blue}{\large\textbf{6}}};
\end{tikzpicture}
\caption{Left, a coloring $\kappa$ of $\G$ as in Figure~\ref{fig:wedge_cycles}, and right, the outcome $\phi_2(\kappa)$.}
\label{fig:map_wedge}
\end{figure}
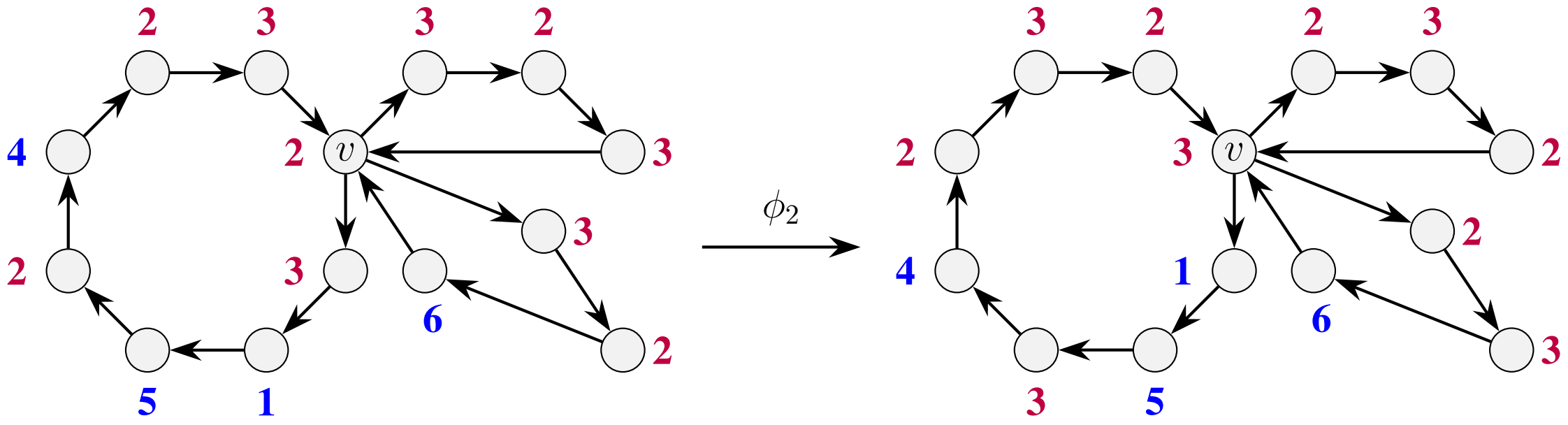

\begin{proof}[Proof of Theorem~\ref{thm:intro:wedge-cycles}]
Suppose $\G$ is a wedge of directed cycles $\C_1, \ldots, \C_r$ sharing the same vertex $v$. We will construct an involution $\phi_i$ on colorings of $\G$ that swaps the number of occurrences of the colors $i$ and $i+1$, and preserves the number of ascents.  Since adjacent transpositions generate the symmetric group, this will imply that $M_\alpha$ and $M_\beta$ have the same coefficients (which are polynomials in $q$) whenever $\alpha$ and $\beta$ are rearrangements of each other, as required.  Since $i$ is fixed for the remainder of this proof, we abbreviate $\phi_i$ as $\phi$\,. 

For a coloring $\kappa$ of $\G$, let $U$ be a connected component of $\G_{i,i+1}$.  It suffices to define $\phi$ for colorings of each such $U$ and then show it has the desired properties; applying $\phi$ to all connected components of $\G_{i, i+1}$ and then leaving all other colors fixed will yield the desired $\phi(\kappa)$. Observe that each $U$ either contains the shared vertex $v$, or is a directed path not containing $v$.  In the latter case, we apply the Shareshian--Wachs involution $\psi_i$ (defined in Subsection~\ref{subsec:involution}), which has the desired property we are looking for: it is an ascent-preserving involution that maps to a proper coloring that has the number of occurrences of $i$ and $i+1$ swapped. 

This leaves us with the case where there exists a (single) connected component $U$ containing $v$. 

For $1\leq j \leq r$, let $U_j = \C_j \cap U$.  The map $\phi$ restricted to $U_j$ depends on the parity of the number of vertices of $U_j$ and on whether $U_j$ is all of $\C_j$.  In all cases, the color on $v$ changes from $i$ to $i+1$, or vice versa, so $\phi$ performs the changes below for all $U_j$ simultaneously, meaning the color of $v$ changes only once.  Refer to Figure~\ref{fig:map_wedge} for an example that includes all three cases below.
\begin{enumerate}
\item If $U_j$ has an odd number of vertices (including the case when its only vertex is $v$), then $\phi$ swaps the colors $i$ and $i+1$ in $U_j$.  In this case, $U_j$ must be a directed path due to the parity of the number of vertices.
\item If $U_j$ has an even number of vertices and $U_j$ is all of $\C_j$, then $\phi$ again just swaps the colors $i$ and $i+1$ or, equivalently, rotates all the colors on $\C_j$ one position counter-clockwise.
\item If $U_j$ is a directed path with an even number of vertices, we first pair up the first and second vertices, third and fourth, and so on. Next, $\phi$ rotates all the colors on $\C_j$ one position, with the direction of rotation chosen so that $v$ gets the color previously assigned to its partner.  Due to this rotation of colors, one of these color occurrences is now outside $U_j$ but $\phi$ still has the desired properties, as checked below.  Another detail is that, since $\phi$ rotates all the colors of $\C_j$\,, we need to be mindful of connected components of $\G_{i, i+1}$ contained in $\C_j\setminus U$.  The colors on these directed paths are modified twice by $\phi$,  once using the Shareshian--Wachs involution $\psi_i$ as described in the previous paragraph, and once through the rotation of the colors of $\C_j$\,. But since these two involutions commute, their composition (in either order) is an involution.  Moreover, we know the $\psi_i$ part of this composition is ascent-preserving and results in a proper coloring, so we only need to check those properties for the rotation.
\end{enumerate}
We see that, in each case, $\phi$ is an involution that results in a proper coloring.  The first case is ascent-preserving since the directed path has an odd number of vertices, whereas the other two cases are ascent-preserving since we are just rotating all the colors along a directed cycle. 

It remains to check that the number of occurrences of the colors $i$ and $i+1$ gets swapped, not counting the color applied to $v$.  In the first two cases, $\phi$ swaps the colors $i$ and $i+1$ throughout $U_j \setminus \{v\}$, so $\phi$ clearly swaps the number of occurrences of each color.  The third case is different since the color changes are not just confined to $U_j$.  For those connected components of $\G_{i, i+1}$ contained in $\C_j\setminus U$, the numbers of occurrences of $i$ and $i+1$ are swapped when we apply $\psi_i$\,. These numbers of occurrences are unchanged by the rotation even though the colors are moved to different vertices.  The other occurrences of $i$ and $i+1$ color $U_j$ to start, but are offset from $U_j$ by one position after applying $\phi$.  So consider a properly colored directed path containing $v$ and with $2m$ vertices, so that $i$ and $i+1$ both have $m$ occurrences, and suppose, without loss of generality, that $v$ is colored $i$.  Thus, not counting the color applied to $v$, we begin with $m-1$ occurrences of color $i$, and $m$ occurrences of color $i+1$.  Applying $\phi$ causes $v$ to be colored $i+1$, meaning that when we exclude $v$, the new proper coloring must have $m-1$ occurrences of color $i+1$, and $m$ occurrences of color $i$, as desired.

We conclude that $\phi$ is an involution on proper colorings of $\G$ that preserves the number of ascents, and swaps the number of occurrences of $i$ and $i+1$, as required. 
\end{proof}

\subsection{Ornamentation by cycles}\label{subsec:ornamentation}

By extending the bijection from the previous proof and using the idea behind Ellzey's criterion, we can prove the symmetry of the final family for this section.

\begin{defn}
Given a graph $\G$, its \emph{$k$-cycle ornamentation} for a fixed $k\geq 3$ is the graph $\Gplus{k}$ obtained by attaching a directed $k$-cycle $v \to v_2 \to v_3 \to \cdots \to v_k \to v$ at every vertex $v$ of $\G$.
\end{defn}

\begin{figure}[htbp]
\begin{tikzpicture}[
  scale=0.6, 
  transform shape, 
  baseline=(current bounding box.center), 
  vertex_style/.style={circle, draw, fill=gray!10, minimum size=0.4cm, inner sep=0pt, font=\scriptsize},
  arrow_style/.style={-{Stealth[length=2.0mm, width=1.3mm]}, thick}
]

  \node[vertex_style] (u1) at (0,0) {};
  \node[vertex_style] (u2) at (-1,1.732) {};
  \node[vertex_style] (u3) at (0,3.464) {};
  \node[vertex_style] (u4) at (2,3.463) {};
  \node[vertex_style] (u5) at (3,1.732) {};
  \node[vertex_style] (u6) at (2,0) {};
  \draw[arrow_style] (u1) -- (u2);
  \draw[arrow_style] (u2) -- (u3);
  \draw[arrow_style] (u3) -- (u4);
  \draw[arrow_style] (u4) -- (u5);
  \draw[arrow_style] (u5) -- (u6);
  \draw[arrow_style] (u6) -- (u1);
  \node[vertex_style] (w1) at (-1.126,-0.65) {};
  \node[vertex_style] (v1) at (0,-1.3) {};
  \draw[arrow_style] (u1) -- (v1);
  \draw[arrow_style] (v1) -- (w1);
  \draw[arrow_style] (w1) -- (u1);
  \node[vertex_style] (w2) at (-2.126,2.382) {};
  \node[vertex_style] (v2) at (-2.126,1.082) {};
  \draw[arrow_style] (u2) -- (v2);
  \draw[arrow_style] (v2) -- (w2);
  \draw[arrow_style] (w2) -- (u2);
  \node[vertex_style] (w3) at (0,4.763) {};
  \node[vertex_style] (v3) at (-1.126,4.113) {};
  \draw[arrow_style] (u3) -- (v3);
  \draw[arrow_style] (v3) -- (w3);
  \draw[arrow_style] (w3) -- (u3);
  \node[vertex_style] (w4) at (3.126,4.113) {};
  \node[vertex_style] (v4) at (2,4.763) {};
  \draw[arrow_style] (u4) -- (v4);
  \draw[arrow_style] (v4) -- (w4);
  \draw[arrow_style] (w4) -- (u4);
  \node[vertex_style] (w5) at (4.126,1.082) {};
  \node[vertex_style] (v5) at (4.126,2.382) {};
  \draw[arrow_style] (u5) -- (v5);
  \draw[arrow_style] (v5) -- (w5);
  \draw[arrow_style] (w5) -- (u5);
  \node[vertex_style] (w6) at (2,-1.3) {};
  \node[vertex_style] (v6) at (3.126,-0.65) {};
  \draw[arrow_style] (u6) -- (v6);
  \draw[arrow_style] (v6) -- (w6);
  \draw[arrow_style] (w6) -- (u6);
\end{tikzpicture}
\caption{The 3-cycle ornamentation of the directed 6-cycle.}
\label{fig:ornamentations}
\end{figure}
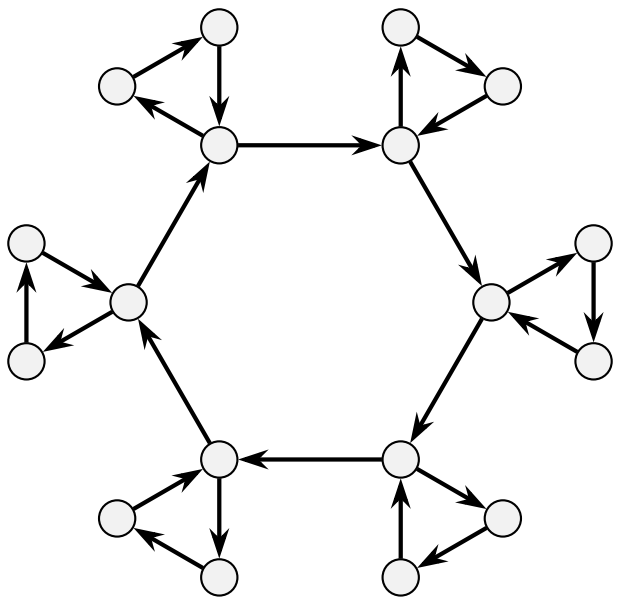

 See Figure~\ref{fig:ornamentations} for an example.
 
\begin{thm}\label{thm:ornamentation}
If a graph $\G$ has no incoming or outgoing triples, then its $k$-cycle ornamentation $\Gplus{k}$ is symmetric.
\end{thm}

\begin{proof}  As in the proof of Theorem~\ref{thm:intro:wedge-cycles}, we will construct an involution $\phi$ on colorings of $\Gplus{k}$ that swaps the number of occurrences of the colors $i$ and $i+1$ while preserving the number of ascents.  In fact, some parts of our involution will follow the one used in that proof.  

For a coloring $\kappa$ and a fixed $i$, let $U$ be a connected component of $(\Gplus{k})_{i,i+1}$.  We will define an involution $\phi$ for each possible $U$ by cases, and then show it has the desired properties.  If $U$ contains no vertices from $\G$, then $U$ will be a directed path, and the Shareshian--Wachs involution $\psi_i$ has the desired properties.  Otherwise, by \cite{Ell17}*{Lemma 5.4} and since $\G$ has no incoming or outgoing triples, the intersection of $U$ and $\G$ is either a directed cycle with an even number of vertices or a directed path.  We will begin with the case of a directed path, and suppose $U \cap \G$ is the path $v_1 \to \cdots \to v_r$.  Among the $k$-cycles added to $\G$, let $\C_j$ denote the cycle containing $v_j$, and let $U_j = U \cap \C_j$. Our involution $\phi$ changes depending on whether $r$ is odd or even.

If $r$ is odd, we apply $\phi$ to each $U_j$ one-by-one.  Each such application of $\phi$ is defined exactly as in the cases numbered (1)--(3) in the proof of Theorem~\ref{thm:intro:wedge-cycles}, with $v_j$ playing the role of $v$ there.  See Figure~\ref{fig:involution-odd-chain} for an example.  
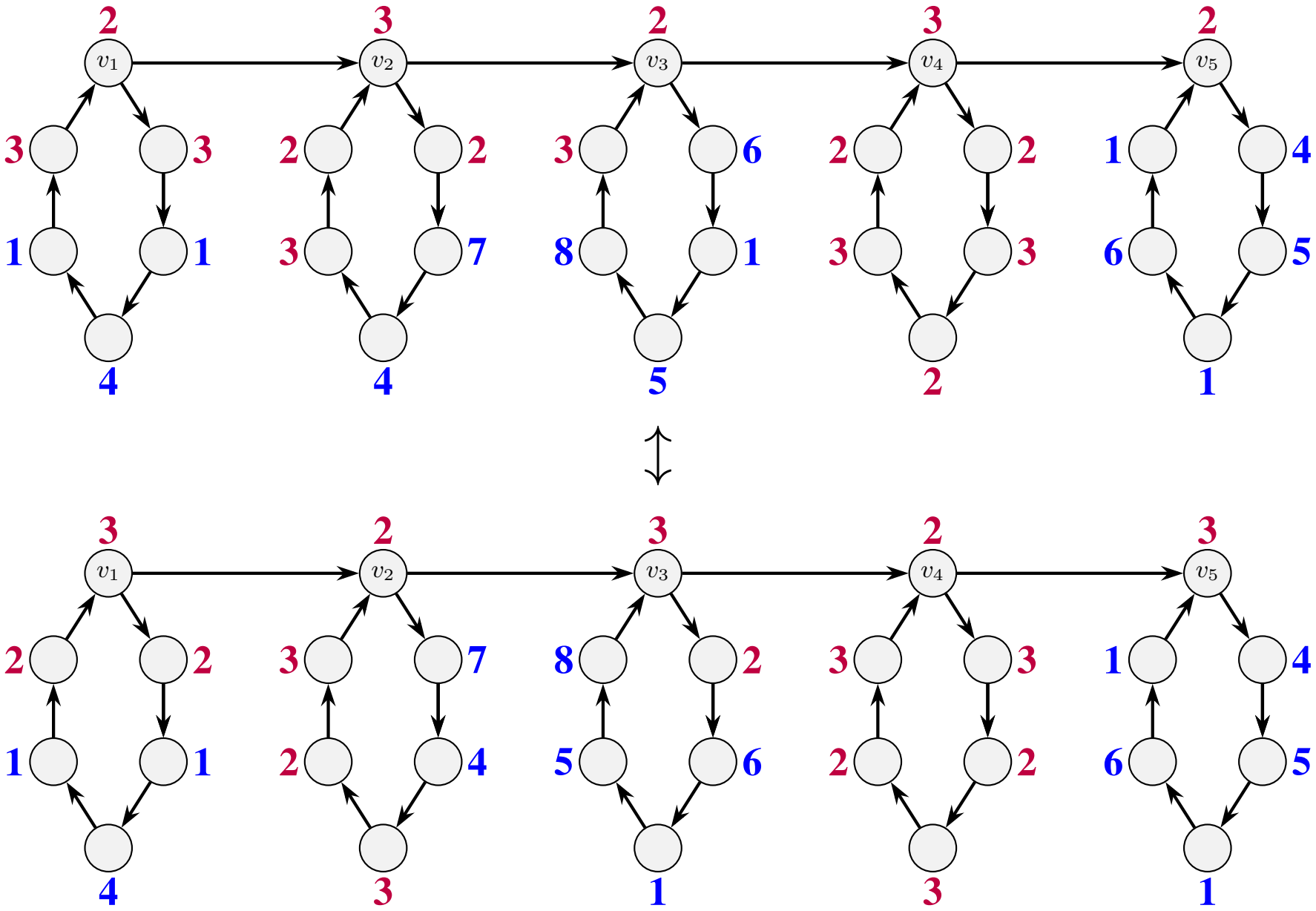
\begin{figure}[htbp]
\begin{tikzpicture}[
  scale=0.7, 
  transform shape, 
  baseline=(current bounding box.center), 
  vertex_style/.style={circle, draw, fill=gray!10, minimum size=0.6cm, inner sep=0pt, font=\scriptsize},
  arrow_style/.style={-{Stealth[length=2.0mm, width=1.3mm]}, thick}
]
\begin{scope}
   \node[vertex_style] (v1) at (0,0) {$v_1$};
  \node[vertex_style] (v2) at (3.5,0) {$v_2$};
  \node[vertex_style] (v3) at (7,0) {$v_3$};
  \node[vertex_style] (v4) at (10.5,0) {$v_4$};
  \node[vertex_style] (v5) at (14,0) {$v_5$};
  \draw[arrow_style] (v1) -- (v2);
  \draw[arrow_style] (v2) -- (v3);
  \draw[arrow_style] (v3) -- (v4);
  \draw[arrow_style] (v4) -- (v5);
  \draw (0, 0.55) node {\textcolor{purple}{\large\textbf{2}}};
  \draw (3.5, 0.55) node {\textcolor{purple}{\large\textbf{3}}};
  \draw (7, 0.55) node {\textcolor{purple}{\large\textbf{2}}};
  \draw (10.5, 0.55) node {\textcolor{purple}{\large\textbf{3}}};
  \draw (14, 0.55) node {\textcolor{purple}{\large\textbf{2}}};

  \node[vertex_style] (v12) at (0.7,-1.1) {};
  \node[vertex_style] (v13) at (0.7,-2.4) {};
  \node[vertex_style] (v14) at (0,-3.5) {};
  \node[vertex_style] (v15) at (-0.7,-2.4) {};
  \node[vertex_style] (v16) at (-0.7,-1.1) {};
  \draw[arrow_style] (v1) -- (v12);
  \draw[arrow_style] (v12) -- (v13);
  \draw[arrow_style] (v12) -- (v13);
  \draw[arrow_style] (v13) -- (v14);
  \draw[arrow_style] (v14) -- (v15);
  \draw[arrow_style] (v15) -- (v16);
  \draw[arrow_style] (v16) -- (v1);
  \draw (-1.2, -1.1) node {\textcolor{purple}{\large\textbf{3}}};
  \draw (1.2, -1.1) node {\textcolor{purple}{\large\textbf{3}}};
    \draw (-1.2, -2.4) node {\textcolor{blue}{\large\textbf{1}}};
  \draw (1.2, -2.4) node {\textcolor{blue}{\large\textbf{1}}};
    \draw (0, -4.05) node {\textcolor{blue}{\large\textbf{4}}};
  
  \node[vertex_style] (v22) at (4.2,-1.1) {};
  \node[vertex_style] (v23) at (4.2,-2.4) {};
  \node[vertex_style] (v24) at (3.5,-3.5) {};
  \node[vertex_style] (v25) at (2.8,-2.4) {};
  \node[vertex_style] (v26) at (2.8,-1.1) {};
  \draw[arrow_style] (v2) -- (v22);
  \draw[arrow_style] (v22) -- (v23);
  \draw[arrow_style] (v22) -- (v23);
  \draw[arrow_style] (v23) -- (v24);
  \draw[arrow_style] (v24) -- (v25);
  \draw[arrow_style] (v25) -- (v26);
  \draw[arrow_style] (v26) -- (v2);
  \draw (2.3, -1.1) node {\textcolor{purple}{\large\textbf{2}}};
  \draw (4.7, -1.1) node {\textcolor{purple}{\large\textbf{2}}};
    \draw (2.3, -2.4) node {\textcolor{purple}{\large\textbf{3}}};
  \draw (4.7, -2.4) node {\textcolor{blue}{\large\textbf{7}}};
    \draw (3.5, -4.05) node {\textcolor{blue}{\large\textbf{4}}};

  \node[vertex_style] (v32) at (7.7,-1.1) {};
  \node[vertex_style] (v33) at (7.7,-2.4) {};
  \node[vertex_style] (v34) at (7,-3.5) {};
  \node[vertex_style] (v35) at (6.3,-2.4) {};
  \node[vertex_style] (v36) at (6.3,-1.1) {};
  \draw[arrow_style] (v3) -- (v32);
  \draw[arrow_style] (v32) -- (v33);
  \draw[arrow_style] (v32) -- (v33);
  \draw[arrow_style] (v33) -- (v34);
  \draw[arrow_style] (v34) -- (v35);
  \draw[arrow_style] (v35) -- (v36);
  \draw[arrow_style] (v36) -- (v3);
  \draw (5.8, -1.1) node {\textcolor{purple}{\large\textbf{3}}};
  \draw (8.2, -1.1) node {\textcolor{blue}{\large\textbf{6}}};
    \draw (5.8, -2.4) node {\textcolor{blue}{\large\textbf{8}}};
  \draw (8.2, -2.4) node {\textcolor{blue}{\large\textbf{1}}};
    \draw (7, -4.05) node {\textcolor{blue}{\large\textbf{5}}};
     
  \node[vertex_style] (v42) at (11.2,-1.1) {};
  \node[vertex_style] (v43) at (11.2,-2.4) {};
  \node[vertex_style] (v44) at (10.5,-3.5) {};
  \node[vertex_style] (v45) at (9.8,-2.4) {};
  \node[vertex_style] (v46) at (9.8,-1.1) {};
  \draw[arrow_style] (v4) -- (v42);
  \draw[arrow_style] (v42) -- (v43);
  \draw[arrow_style] (v42) -- (v43);
  \draw[arrow_style] (v43) -- (v44);
  \draw[arrow_style] (v44) -- (v45);
  \draw[arrow_style] (v45) -- (v46);
  \draw[arrow_style] (v46) -- (v4);
   \draw (9.3, -1.1) node {\textcolor{purple}{\large\textbf{2}}};
  \draw (11.7, -1.1) node {\textcolor{purple}{\large\textbf{2}}};
    \draw (9.3, -2.4) node {\textcolor{purple}{\large\textbf{3}}};
  \draw (11.7, -2.4) node {\textcolor{purple}{\large\textbf{3}}};
    \draw (10.5, -4.05) node {\textcolor{purple}{\large\textbf{2}}};
   
  \node[vertex_style] (v52) at (14.7,-1.1) {};
  \node[vertex_style] (v53) at (14.7,-2.4) {};
  \node[vertex_style] (v54) at (14,-3.5) {};
  \node[vertex_style] (v55) at (13.3,-2.4) {};
  \node[vertex_style] (v56) at (13.3,-1.1) {};
  \draw[arrow_style] (v5) -- (v52);
  \draw[arrow_style] (v52) -- (v53);
  \draw[arrow_style] (v52) -- (v53);
  \draw[arrow_style] (v53) -- (v54);
  \draw[arrow_style] (v54) -- (v55);
  \draw[arrow_style] (v55) -- (v56);
  \draw[arrow_style] (v56) -- (v5);
    \draw (12.8, -1.1) node {\textcolor{blue}{\large\textbf{1}}};
  \draw (15.2, -1.1) node {\textcolor{blue}{\large\textbf{4}}};
    \draw (12.8, -2.4) node {\textcolor{blue}{\large\textbf{6}}};
  \draw (15.2, -2.4) node {\textcolor{blue}{\large\textbf{5}}};
    \draw (14, -4.05) node {\textcolor{blue}{\large\textbf{1}}};
  \draw (7, -5.0) node {\LARGE $\updownarrow$};
\end{scope}

\begin{scope}[yshift = -6.5cm]
  \node[vertex_style] (v1) at (0,0) {$v_1$};
  \node[vertex_style] (v2) at (3.5,0) {$v_2$};
  \node[vertex_style] (v3) at (7,0) {$v_3$};
  \node[vertex_style] (v4) at (10.5,0) {$v_4$};
  \node[vertex_style] (v5) at (14,0) {$v_5$};
  \draw[arrow_style] (v1) -- (v2);
  \draw[arrow_style] (v2) -- (v3);
  \draw[arrow_style] (v3) -- (v4);
  \draw[arrow_style] (v4) -- (v5);
  \draw (0, 0.55) node {\textcolor{purple}{\large\textbf{3}}};
  \draw (3.5, 0.55) node {\textcolor{purple}{\large\textbf{2}}};
  \draw (7, 0.55) node {\textcolor{purple}{\large\textbf{3}}};
  \draw (10.5, 0.55) node {\textcolor{purple}{\large\textbf{2}}};
  \draw (14, 0.55) node {\textcolor{purple}{\large\textbf{3}}};

  \node[vertex_style] (v12) at (0.7,-1.1) {};
  \node[vertex_style] (v13) at (0.7,-2.4) {};
  \node[vertex_style] (v14) at (0,-3.5) {};
  \node[vertex_style] (v15) at (-0.7,-2.4) {};
  \node[vertex_style] (v16) at (-0.7,-1.1) {};
  \draw[arrow_style] (v1) -- (v12);
  \draw[arrow_style] (v12) -- (v13);
  \draw[arrow_style] (v12) -- (v13);
  \draw[arrow_style] (v13) -- (v14);
  \draw[arrow_style] (v14) -- (v15);
  \draw[arrow_style] (v15) -- (v16);
  \draw[arrow_style] (v16) -- (v1);
  \draw (-1.2, -1.1) node {\textcolor{purple}{\large\textbf{2}}};
  \draw (1.2, -1.1) node {\textcolor{purple}{\large\textbf{2}}};
    \draw (-1.2, -2.4) node {\textcolor{blue}{\large\textbf{1}}};
  \draw (1.2, -2.4) node {\textcolor{blue}{\large\textbf{1}}};
    \draw (0, -4.05) node {\textcolor{blue}{\large\textbf{4}}};
  
  \node[vertex_style] (v22) at (4.2,-1.1) {};
  \node[vertex_style] (v23) at (4.2,-2.4) {};
  \node[vertex_style] (v24) at (3.5,-3.5) {};
  \node[vertex_style] (v25) at (2.8,-2.4) {};
  \node[vertex_style] (v26) at (2.8,-1.1) {};
  \draw[arrow_style] (v2) -- (v22);
  \draw[arrow_style] (v22) -- (v23);
  \draw[arrow_style] (v22) -- (v23);
  \draw[arrow_style] (v23) -- (v24);
  \draw[arrow_style] (v24) -- (v25);
  \draw[arrow_style] (v25) -- (v26);
  \draw[arrow_style] (v26) -- (v2);
  \draw (2.3, -1.1) node {\textcolor{purple}{\large\textbf{3}}};
  \draw (4.7, -1.1) node {\textcolor{blue}{\large\textbf{7}}};
    \draw (2.3, -2.4) node {\textcolor{purple}{\large\textbf{2}}};
  \draw (4.7, -2.4) node {\textcolor{blue}{\large\textbf{4}}};
    \draw (3.5, -4.05) node {\textcolor{purple}{\large\textbf{3}}};

  \node[vertex_style] (v32) at (7.7,-1.1) {};
  \node[vertex_style] (v33) at (7.7,-2.4) {};
  \node[vertex_style] (v34) at (7,-3.5) {};
  \node[vertex_style] (v35) at (6.3,-2.4) {};
  \node[vertex_style] (v36) at (6.3,-1.1) {};
  \draw[arrow_style] (v3) -- (v32);
  \draw[arrow_style] (v32) -- (v33);
  \draw[arrow_style] (v32) -- (v33);
  \draw[arrow_style] (v33) -- (v34);
  \draw[arrow_style] (v34) -- (v35);
  \draw[arrow_style] (v35) -- (v36);
  \draw[arrow_style] (v36) -- (v3);
  \draw (5.8, -1.1) node {\textcolor{blue}{\large\textbf{8}}};
  \draw (8.2, -1.1) node {\textcolor{purple}{\large\textbf{2}}};
   \draw (5.8, -2.4) node {\textcolor{blue}{\large\textbf{5}}};
  \draw (8.2, -2.4) node {\textcolor{blue}
{\large\textbf{6}}};
    \draw (7, -4.05) node {\textcolor{blue}{\large\textbf{1}}};
     
  \node[vertex_style] (v42) at (11.2,-1.1) {};
  \node[vertex_style] (v43) at (11.2,-2.4) {};
  \node[vertex_style] (v44) at (10.5,-3.5) {};
  \node[vertex_style] (v45) at (9.8,-2.4) {};
  \node[vertex_style] (v46) at (9.8,-1.1) {};
  \draw[arrow_style] (v4) -- (v42);
  \draw[arrow_style] (v42) -- (v43);
  \draw[arrow_style] (v42) -- (v43);
  \draw[arrow_style] (v43) -- (v44);
  \draw[arrow_style] (v44) -- (v45);
  \draw[arrow_style] (v45) -- (v46);
  \draw[arrow_style] (v46) -- (v4);
   \draw (9.3, -1.1) node {\textcolor{purple}{\large\textbf{3}}};
  \draw (11.7, -1.1) node {\textcolor{purple}{\large\textbf{3}}};
    \draw (9.3, -2.4) node {\textcolor{purple}{\large\textbf{2}}};
  \draw (11.7, -2.4) node {\textcolor{purple}{\large\textbf{2}}};
    \draw (10.5, -4.05) node {\textcolor{purple}{\large\textbf{3}}};
   
  \node[vertex_style] (v52) at (14.7,-1.1) {};
  \node[vertex_style] (v53) at (14.7,-2.4) {};
  \node[vertex_style] (v54) at (14,-3.5) {};
  \node[vertex_style] (v55) at (13.3,-2.4) {};
  \node[vertex_style] (v56) at (13.3,-1.1) {};
  \draw[arrow_style] (v5) -- (v52);
  \draw[arrow_style] (v52) -- (v53);
  \draw[arrow_style] (v52) -- (v53);
  \draw[arrow_style] (v53) -- (v54);
  \draw[arrow_style] (v54) -- (v55);
  \draw[arrow_style] (v55) -- (v56);
  \draw[arrow_style] (v56) -- (v5);
    \draw (12.8, -1.1) node {\textcolor{blue}{\large\textbf{1}}};
  \draw (15.2, -1.1) node {\textcolor{blue}{\large\textbf{4}}};
    \draw (12.8, -2.4) node {\textcolor{blue}{\large\textbf{6}}};
  \draw (15.2, -2.4) node {\textcolor{blue}{\large\textbf{5}}};
    \draw (14, -4.05) node {\textcolor{blue}{\large\textbf{1}}};
\end{scope}

\end{tikzpicture}
\caption{An example of the involution on a connected component $U$ when $r=5$ is odd, $k=6$, and $i=2$.  The colors on the vertices of $U$ are shown in purple, and we show the entire $k$-cycle when it intersects $U$.}
\label{fig:involution-odd-chain}
\end{figure}
As in that proof, we see that $\phi$ is indeed an involution.  Since the color of every $v_j$ will change from $i$ to $i+1$ or vice versa, $\phi(\kappa)$ is a proper coloring along $U \cap \G$, and $\phi$ is ascent-preserving there since $r$ is odd.  The proper and ascent-preserving properties also hold in each $\C_j$ since $\phi$ either swaps the colors $i$ and $i+1$ along a directed path with an odd number of vertices, or rotates all the colors along the entire directed cycle.  Finally, to see that the numbers of occurrences of $i$ and $i+1$ get swapped, it is enough to observe that these colors are swapped whenever $U_j$ has an odd number of vertices. Thus we have the desired involution when $r$ is odd.

When $r$ is even, the first step of our involution $\phi$ is to apply the involution from the previous paragraph.  The result will have all the desired properties except that $\phi$ will no longer be ascent-preserving along the directed path $U \cap \G$.  To fix this,
the second step of $\phi$ begins by pairing up the cycles by pairing $\C_1$ and $\C_2$, and so on, finishing with $\C_{r-1}$ paired with $\C_r$.  Then for each pair $\C_j$ and $\C_{j+1}$, do a direct swap of all colors on $\C_j$ with those on $\C_{j+1}$, keeping their relative positions within the $k$-cycle.  See Figure \ref{fig:involution-even-chain} for an example of the result of both steps of $\phi$. 
\begin{figure}[htbp]
\begin{tikzpicture}[
  scale=0.7, 
  transform shape, 
  baseline=(current bounding box.center), 
  vertex_style/.style={circle, draw, fill=gray!10, minimum size=0.6cm, inner sep=0pt, font=\scriptsize},
  arrow_style/.style={-{Stealth[length=2.0mm, width=1.3mm]}, thick}
]
\begin{scope}
   \node[vertex_style] (v1) at (0,0) {$v_1$};
  \node[vertex_style] (v2) at (3.5,0) {$v_2$};
  \node[vertex_style] (v3) at (7,0) {$v_3$};
  \node[vertex_style] (v4) at (10.5,0) {$v_4$};
  \draw[arrow_style] (v1) -- (v2);
  \draw[arrow_style] (v2) -- (v3);
  \draw[arrow_style] (v3) -- (v4);
  \draw (0, 0.55) node {\textcolor{purple}{\large\textbf{2}}};
  \draw (3.5, 0.55) node {\textcolor{purple}{\large\textbf{3}}};
  \draw (7, 0.55) node {\textcolor{purple}{\large\textbf{2}}};
  \draw (10.5, 0.55) node {\textcolor{purple}{\large\textbf{3}}};

  \node[vertex_style] (v12) at (0.7,-1.1) {};
  \node[vertex_style] (v13) at (0.7,-2.4) {};
  \node[vertex_style] (v14) at (0,-3.5) {};
  \node[vertex_style] (v15) at (-0.7,-2.4) {};
  \node[vertex_style] (v16) at (-0.7,-1.1) {};
  \draw[arrow_style] (v1) -- (v12);
  \draw[arrow_style] (v12) -- (v13);
  \draw[arrow_style] (v13) -- (v14);
  \draw[arrow_style] (v14) -- (v15);
  \draw[arrow_style] (v15) -- (v16);
  \draw[arrow_style] (v16) -- (v1);
  \draw (-1.2, -1.1) node {\textcolor{purple}{\large\textbf{3}}};
  \draw (1.2, -1.1) node {\textcolor{purple}{\large\textbf{3}}};
    \draw (-1.2, -2.4) node {\textcolor{blue}{\large\textbf{1}}};
  \draw (1.2, -2.4) node {\textcolor{blue}{\large\textbf{1}}};
    \draw (0, -4.05) node {\textcolor{blue}{\large\textbf{4}}};
  
  \node[vertex_style] (v22) at (4.2,-1.1) {};
  \node[vertex_style] (v23) at (4.2,-2.4) {};
  \node[vertex_style] (v24) at (3.5,-3.5) {};
  \node[vertex_style] (v25) at (2.8,-2.4) {};
  \node[vertex_style] (v26) at (2.8,-1.1) {};
  \draw[arrow_style] (v2) -- (v22);
  \draw[arrow_style] (v22) -- (v23);
  \draw[arrow_style] (v23) -- (v24);
  \draw[arrow_style] (v24) -- (v25);
  \draw[arrow_style] (v25) -- (v26);
  \draw[arrow_style] (v26) -- (v2);
  \draw (2.3, -1.1) node {\textcolor{purple}{\large\textbf{2}}};
  \draw (4.7, -1.1) node {\textcolor{purple}{\large\textbf{2}}};
    \draw (2.3, -2.4) node {\textcolor{purple}{\large\textbf{3}}};
  \draw (4.7, -2.4) node {\textcolor{blue}{\large\textbf{7}}};
    \draw (3.5, -4.05) node {\textcolor{blue}{\large\textbf{4}}};

  \node[vertex_style] (v32) at (7.7,-1.1) {};
  \node[vertex_style] (v33) at (7.7,-2.4) {};
  \node[vertex_style] (v34) at (7,-3.5) {};
  \node[vertex_style] (v35) at (6.3,-2.4) {};
  \node[vertex_style] (v36) at (6.3,-1.1) {};
  \draw[arrow_style] (v3) -- (v32);
  \draw[arrow_style] (v32) -- (v33);
  \draw[arrow_style] (v33) -- (v34);
  \draw[arrow_style] (v34) -- (v35);
  \draw[arrow_style] (v35) -- (v36);
  \draw[arrow_style] (v36) -- (v3);
  \draw (5.8, -1.1) node {\textcolor{purple}{\large\textbf{3}}};
  \draw (8.2, -1.1) node {\textcolor{blue}{\large\textbf{6}}};
    \draw (5.8, -2.4) node {\textcolor{blue}{\large\textbf{8}}};
  \draw (8.2, -2.4) node {\textcolor{blue}{\large\textbf{1}}};
    \draw (7, -4.05) node {\textcolor{blue}{\large\textbf{5}}};
     
  \node[vertex_style] (v42) at (11.2,-1.1) {};
  \node[vertex_style] (v43) at (11.2,-2.4) {};
  \node[vertex_style] (v44) at (10.5,-3.5) {};
  \node[vertex_style] (v45) at (9.8,-2.4) {};
  \node[vertex_style] (v46) at (9.8,-1.1) {};
  \draw[arrow_style] (v4) -- (v42);
  \draw[arrow_style] (v42) -- (v43);
  \draw[arrow_style] (v43) -- (v44);
  \draw[arrow_style] (v44) -- (v45);
  \draw[arrow_style] (v45) -- (v46);
  \draw[arrow_style] (v46) -- (v4);
   \draw (9.3, -1.1) node {\textcolor{purple}{\large\textbf{2}}};
  \draw (11.7, -1.1) node {\textcolor{purple}{\large\textbf{2}}};
    \draw (9.3, -2.4) node {\textcolor{purple}{\large\textbf{3}}};
  \draw (11.7, -2.4) node {\textcolor{purple}{\large\textbf{3}}};
    \draw (10.5, -4.05) node {\textcolor{purple}{\large\textbf{2}}};
   
\draw (5.25, -5.0) node {\LARGE $\updownarrow$};
\end{scope}

\begin{scope}[yshift = -6.5cm]
  \node[vertex_style] (v1) at (0,0) {$v_1$};
  \node[vertex_style] (v2) at (3.5,0) {$v_2$};
  \node[vertex_style] (v3) at (7,0) {$v_3$};
  \node[vertex_style] (v4) at (10.5,0) {$v_4$};
  \draw[arrow_style] (v1) -- (v2);
  \draw[arrow_style] (v2) -- (v3);
  \draw[arrow_style] (v3) -- (v4);
  \draw (0, 0.55) node {\textcolor{purple}{\large\textbf{2}}};
  \draw (3.5, 0.55) node {\textcolor{purple}{\large\textbf{3}}};
  \draw (7, 0.55) node {\textcolor{purple}{\large\textbf{2}}};
  \draw (10.5, 0.55) node {\textcolor{purple}{\large\textbf{3}}};

  \node[vertex_style] (v12) at (0.7,-1.1) {};
  \node[vertex_style] (v13) at (0.7,-2.4) {};
  \node[vertex_style] (v14) at (0,-3.5) {};
  \node[vertex_style] (v15) at (-0.7,-2.4) {};
  \node[vertex_style] (v16) at (-0.7,-1.1) {};
  \draw[arrow_style] (v1) -- (v12);
  \draw[arrow_style] (v12) -- (v13);
  \draw[arrow_style] (v13) -- (v14);
  \draw[arrow_style] (v14) -- (v15);
  \draw[arrow_style] (v15) -- (v16);
  \draw[arrow_style] (v16) -- (v1);
  \draw (-1.2, -1.1) node {\textcolor{purple}{\large\textbf{3}}};
  \draw (1.2, -1.1) node {\textcolor{blue}{\large\textbf{7}}};
    \draw (-1.2, -2.4) node {\textcolor{purple}{\large\textbf{2}}};
  \draw (1.2, -2.4) node {\textcolor{blue}{\large\textbf{4}}};
    \draw (0, -4.05) node {\textcolor{purple}{\large\textbf{3}}};
  
  \node[vertex_style] (v22) at (4.2,-1.1) {};
  \node[vertex_style] (v23) at (4.2,-2.4) {};
  \node[vertex_style] (v24) at (3.5,-3.5) {};
  \node[vertex_style] (v25) at (2.8,-2.4) {};
  \node[vertex_style] (v26) at (2.8,-1.1) {};
  \draw[arrow_style] (v2) -- (v22);
  \draw[arrow_style] (v22) -- (v23);
  \draw[arrow_style] (v23) -- (v24);
  \draw[arrow_style] (v24) -- (v25);
  \draw[arrow_style] (v25) -- (v26);
  \draw[arrow_style] (v26) -- (v2);
  \draw (2.3, -1.1) node {\textcolor{purple}{\large\textbf{2}}};
  \draw (4.7, -1.1) node {\textcolor{purple}{\large\textbf{2}}};
    \draw (2.3, -2.4) node {\textcolor{blue}{\large\textbf{1}}};
  \draw (4.7, -2.4) node {\textcolor{blue}{\large\textbf{1}}};
    \draw (3.5, -4.05) node {\textcolor{blue}{\large\textbf{4}}};

  \node[vertex_style] (v32) at (7.7,-1.1) {};
  \node[vertex_style] (v33) at (7.7,-2.4) {};
  \node[vertex_style] (v34) at (7,-3.5) {};
  \node[vertex_style] (v35) at (6.3,-2.4) {};
  \node[vertex_style] (v36) at (6.3,-1.1) {};
  \draw[arrow_style] (v3) -- (v32);
  \draw[arrow_style] (v32) -- (v33);
  \draw[arrow_style] (v33) -- (v34);
  \draw[arrow_style] (v34) -- (v35);
  \draw[arrow_style] (v35) -- (v36);
  \draw[arrow_style] (v36) -- (v3);
  \draw (5.8, -1.1) node {\textcolor{purple}{\large\textbf{3}}};
  \draw (8.2, -1.1) node {\textcolor{purple}{\large\textbf{3}}};
   \draw (5.8, -2.4) node {\textcolor{purple}{\large\textbf{2}}};
  \draw (8.2, -2.4) node {\textcolor{purple}
{\large\textbf{2}}};
    \draw (7, -4.05) node {\textcolor{purple}{\large\textbf{3}}};
     
  \node[vertex_style] (v42) at (11.2,-1.1) {};
  \node[vertex_style] (v43) at (11.2,-2.4) {};
  \node[vertex_style] (v44) at (10.5,-3.5) {};
  \node[vertex_style] (v45) at (9.8,-2.4) {};
  \node[vertex_style] (v46) at (9.8,-1.1) {};
  \draw[arrow_style] (v4) -- (v42);
  \draw[arrow_style] (v42) -- (v43);
  \draw[arrow_style] (v43) -- (v44);
  \draw[arrow_style] (v44) -- (v45);
  \draw[arrow_style] (v45) -- (v46);
  \draw[arrow_style] (v46) -- (v4);
   \draw (9.3, -1.1) node {\textcolor{blue}{\large\textbf{8}}};
  \draw (11.7, -1.1) node {\textcolor{purple}{\large\textbf{2}}};
    \draw (9.3, -2.4) node {\textcolor{blue}{\large\textbf{5}}};
  \draw (11.7, -2.4) node {\textcolor{blue}{\large\textbf{6}}};
    \draw (10.5, -4.05) node {\textcolor{blue}{\large\textbf{1}}};
\end{scope}
\end{tikzpicture}
\caption{An example of the involution when $r=4$ is even, $k=6$, and $i=2$.  The first step of the involution can be seen by looking at the first four cycles in Figure~\ref{fig:involution-odd-chain}.}
\label{fig:involution-even-chain}
\end{figure}
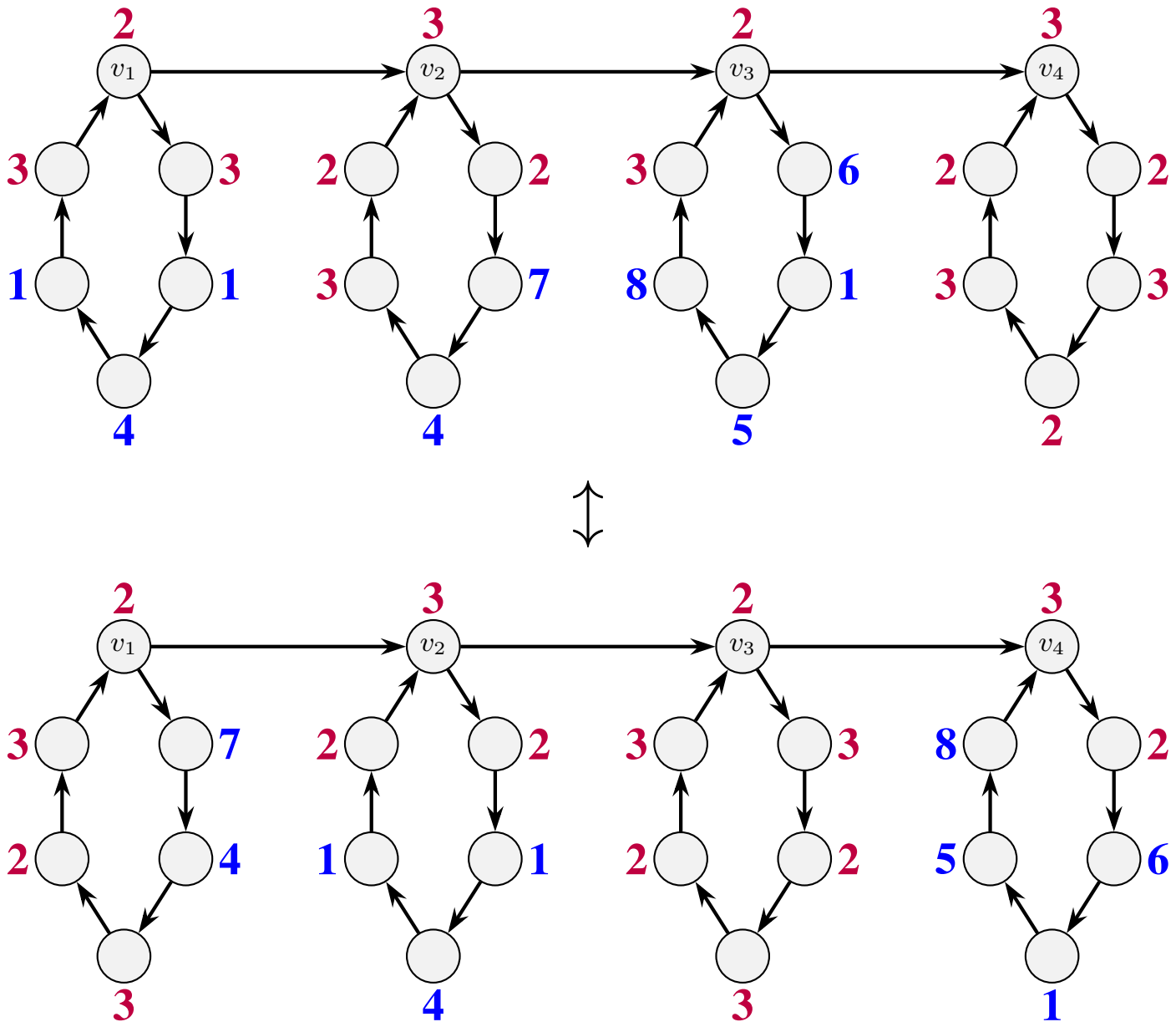
In particular, if $\kappa(v_j)=i$ and $\kappa(v_{j+1}) = i+1$, then after the first step of the involution, $v_j$ will be colored $i+1$ and $v_{j+1}$ will be colored $i$. The second step will again swap these colors, meaning that $\phi(\kappa)$ and $\kappa$ agree along $U \cap \G$, so $\phi$ is ascent-preserving there. The second step is also an involution that results in a proper coloring, and does not change the content or the number of ascents in the cycles. Thus we have the desired involution when $r$ is even.

Finally, we consider the case when $U \cap \G$ is a directed cycle with an even number of vertices.   In this case, we can just use the involution from the case when $r$ is odd because it will be ascent-preserving along $U \cap \G$.

As in the proof of Theorem~\ref{thm:intro:wedge-cycles}, if a connected component of $(\Gplus{k})_{i,i+1}$ contains no vertex from $\G$, then its colors can be both modified by the Shareshian--Wachs involution $\psi_i$ and moved by $\phi$ as described here, but again these operations commute and their composition has the desired properties.

Since we have an involution with the desired properties in all three cases, we conclude that $\Gplus{k}$ is symmetric.
\end{proof}

\begin{rmk}
A preliminary calculation gives hope for weakening the hypothesis of Theorem~\ref{thm:ornamentation}.  Let $\G$ be the graph formed from the directed 4-cycle by reversing one of its edges.  Then $\G$ is the symmetric graph with the fewest vertices that has an outgoing or incoming triple (it has one of each). Using \cite{sagemath}, we have checked that $\Gplus{3}$ is symmetric.  It would be interesting to determine the full set of symmetric $k$-cycle ornamentations.
\end{rmk}

\section{Chorded cycles and their extensions}\label{sec:families}

Our goal for this section is to prove that two other classes of graphs are symmetric.  The ascent-preserving bijection used in this section is more elaborate.

\subsection{Chorded cycles and a generalization}\label{subsec:chorded_cycles_lemmas}

A \emph{chorded cycle} is a directed cycle together with an extra edge connecting two nonadjacent vertices.

An oriented graph $\G$ is called an \emph{extended chorded cycle} if it is constructed in the following manner. Start with a ``hub'' edge, say $u\to w$.  Then construct $\G$ by joining three cycle graphs, $A$, $B$, and $C$, so that each pair of cycles intersects precisely in the edge $(u,w)$, and
\begin{itemize}
    \item $A$ is an acyclic orientation of a cycle, where the endpoints $u,w$ of the shared edge are the unique source and sink of $A$.
    \item $B$ is a directed cycle.
    \item $C$ is a directed cycle.
\end{itemize}
Note that if $\G$ is similarly constructed but only with cycles $A$ and $B$, then $\G$ is a chorded cycle.

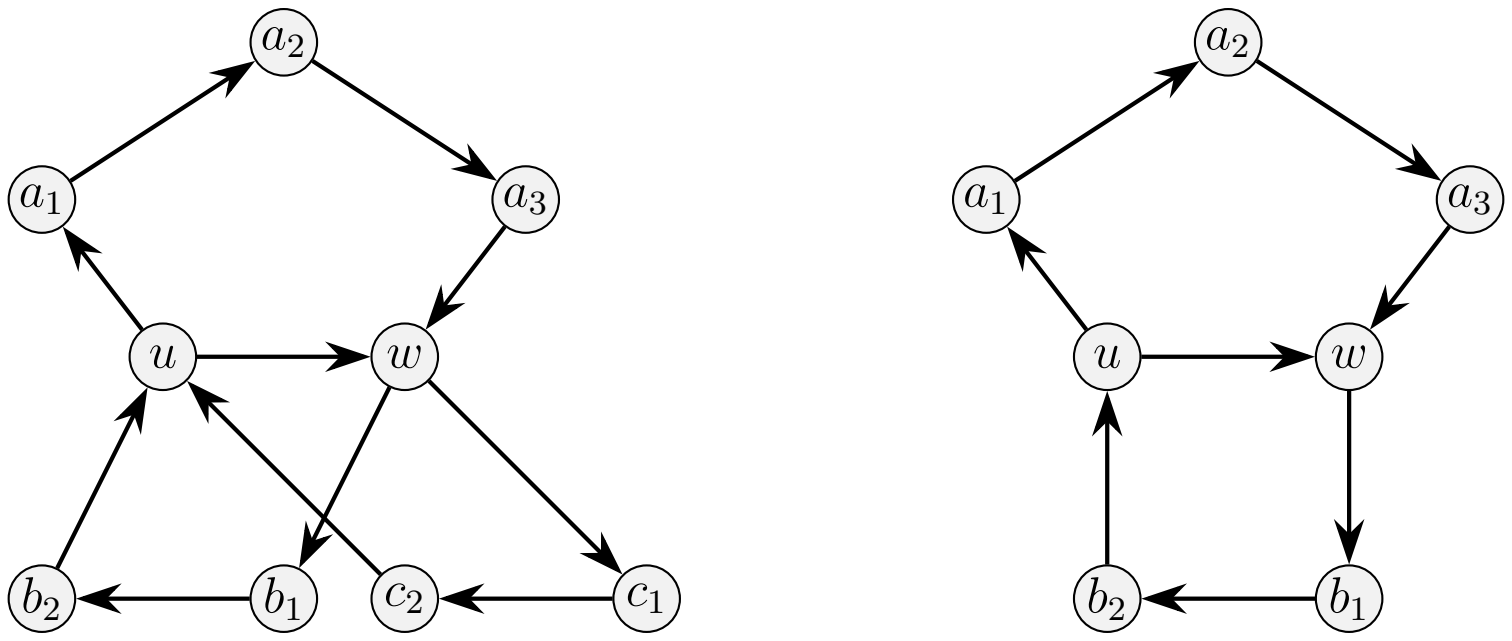
\begin{figure}[htbp]
    \centering
\begin{tikzpicture}[
  scale=0.8, 
  transform shape, 
  baseline=(current bounding box.center), 
  vertex_style/.style={circle, draw, fill=gray!10, minimum size=0.55cm, inner sep=0pt},
  arrow_style/.style={-{Stealth[length=3.0mm, width=2mm]}, thick}
]
  \node[vertex_style] (b2) at (-1,0) {$b_2$};
  \node[vertex_style] (u) at (0,2) {$u$};
  \node[vertex_style] (w) at (2,2) {$w$};
  \node[vertex_style] (b1) at (1,0) {$b_1$};
  \node[vertex_style] (a1) at (-1, 3.3) {$a_1$};
  \node[vertex_style] (a2) at (1, 4.6) {$a_2$};
  \node[vertex_style] (a3) at (3, 3.3) {$a_3$};
  \node[vertex_style] (c1) at (4,0) {$c_1$};
  \node[vertex_style] (c2) at (2,0) {$c_2$};
  \path[arrow_style] (b1) edge (b2);
  \path[arrow_style] (b2) edge (u);
  \path[arrow_style] (c2) edge (u);
   \path[arrow_style] (c1) edge (c2);
  \path[arrow_style] (w) edge (c1);
  \path[arrow_style] (u) edge (w);
  \path[arrow_style] (w) edge (b1);
  \path[arrow_style] (u) edge (a1);
  \path[arrow_style] (a1) edge (a2);
  \path[arrow_style] (a2) edge (a3);
  \path[arrow_style] (a3) edge (w);
\end{tikzpicture}
\qquad\qquad
\begin{tikzpicture}[
  scale=0.8, 
  transform shape, 
  baseline=(current bounding box.center), 
  vertex_style/.style={circle, draw, fill=gray!10, minimum size=0.55cm, inner sep=0pt},
  arrow_style/.style={-{Stealth[length=3.0mm, width=2mm]}, thick}
]
  \node[vertex_style] (b2) at (0,0) {$b_2$};
  \node[vertex_style] (u) at (0,2) {$u$};
  \node[vertex_style] (w) at (2,2) {$w$};
  \node[vertex_style] (b1) at (2,0) {$b_1$};
  \node[vertex_style] (a1) at (-1, 3.3) {$a_1$};
  \node[vertex_style] (a2) at (1, 4.6) {$a_2$};
  \node[vertex_style] (a3) at (3, 3.3) {$a_3$};
  \path[arrow_style] (b1) edge (b2);
  \path[arrow_style] (b2) edge (u);
  \path[arrow_style] (u) edge (w);
  \path[arrow_style] (w) edge (b1);
  \path[arrow_style] (u) edge (a1);
  \path[arrow_style] (a1) edge (a2);
  \path[arrow_style] (a2) edge (a3);
  \path[arrow_style] (a3) edge (w);
\end{tikzpicture}
    \caption{Example of an extended chorded cycle (left) and a chorded cycle (right).}
    \label{fig:cc}
\end{figure}

We label the vertices in $A$ by $u\to a_1\to a_2\to\cdots\to a_\alpha\to w$, vertices in $B$ with $w\to b_1\to\cdots\to b_\beta\to u$, and vertices in $C$ with $w\to c_1\to\cdots\to c_\gamma\to u$. For the rest of this section, we assume (extended) chorded cycles always have the edge $(u,w)$ drawn horizontally. See Figure~\ref{fig:cc} for an example of an extended chorded cycle and a chorded cycle, with labels as defined above. 

Recall that $\mathcal{C}(\G)$ denotes the set of (proper) colorings of $\G$. Throughout this section, we fix $t$ and consider only colorings that use exactly the colors $\{1,\ldots,t\}$. To prove symmetry, it suffices to show that for each $1\le i<t$ there is an ascent-preserving bijection that interchanges the multiplicities of colors $i$ and $i+1$ and leaves all other multiplicities unchanged. For a given coloring of $\G$, recall that $\G_{i,i+1}$ is the subgraph of $\G$ induced by the vertices colored $i$ and $i+1$. For any given $i$, the set of colorings is a disjoint union of $K_{i,i+1}(\G)$ and $L_{i,i+1}(\G)$, where $K_{i,i+1}(\G)$ is the set of colorings of $\G$ such that $\G_{i,i+1}$ does not include the edge $(u,w)$, and $L_{i,i+1}(\G)$ is the set of colorings of $\G$ such that $\G_{i,i+1}$ includes the edge $(u,w)$.

We first establish several lemmas about operations that we will apply to show the symmetry. Inspired by the operations of \cite{GPS24} on mixed mountain graphs, we define operations on extended chorded cycles. While the settings and definitions differ from \cite{GPS24}, some of the arguments below have a similar flavor.

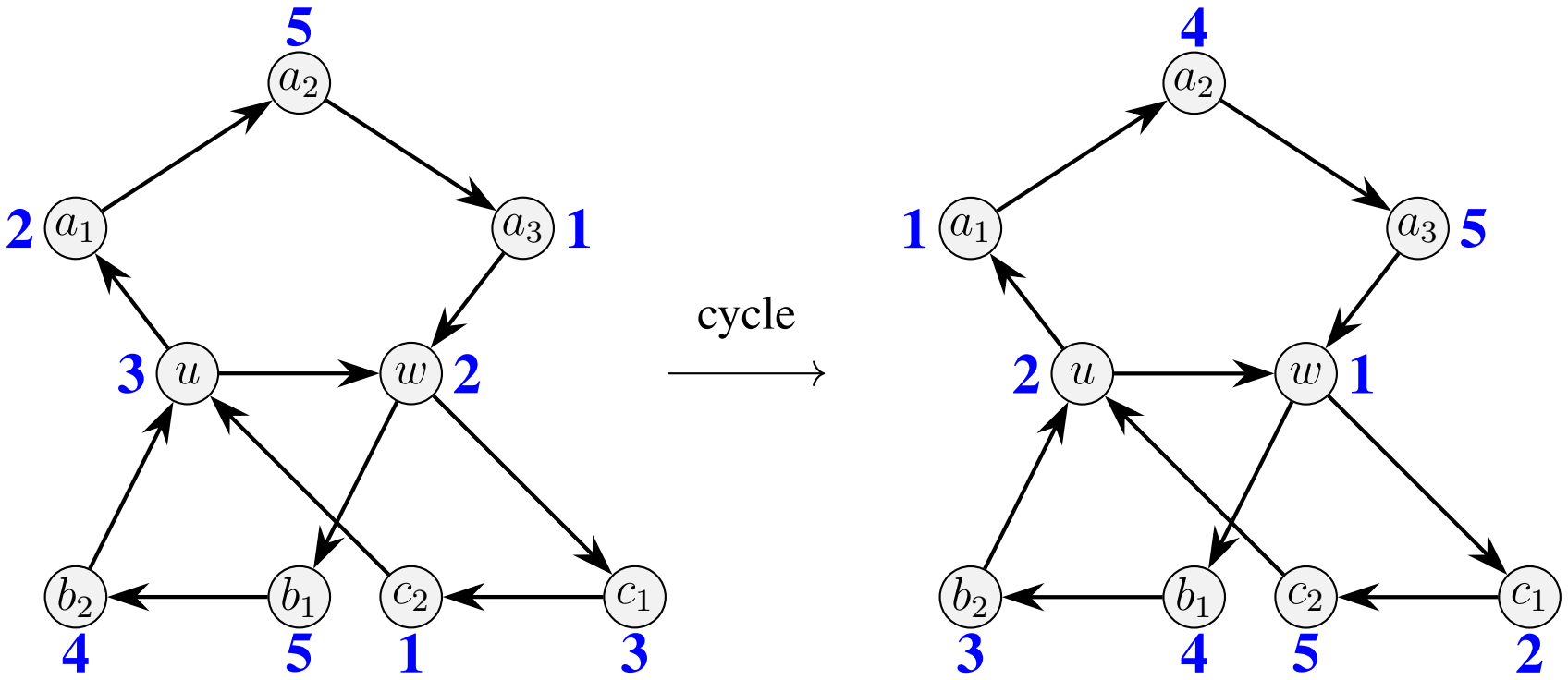
\begin{figure}[htbp]
    \centering
\begin{tikzpicture}[
  scale=0.8, 
  transform shape, 
  baseline=(current bounding box.center), 
  vertex_style/.style={circle, draw, fill=gray!10, minimum size=0.55cm, inner sep=0pt},
  arrow_style/.style={-{Stealth[length=3.0mm, width=2mm]}, thick}
]
  \node[vertex_style] (b2) at (-1,0) {$b_2$};
  \node[vertex_style] (u) at (0,2) {$u$};
  \node[vertex_style] (w) at (2,2) {$w$};
  \node[vertex_style] (b1) at (1,0) {$b_1$};
  \node[vertex_style] (a1) at (-1, 3.3) {$a_1$};
  \node[vertex_style] (a2) at (1, 4.6) {$a_2$};
  \node[vertex_style] (a3) at (3, 3.3) {$a_3$};
  \node[vertex_style] (c1) at (4,0) {$c_1$};
  \node[vertex_style] (c2) at (2,0) {$c_2$};
  \path[arrow_style] (b1) edge (b2);
  \path[arrow_style] (b2) edge (u);
  \path[arrow_style] (c2) edge (u);
   \path[arrow_style] (c1) edge (c2);
  \path[arrow_style] (w) edge (c1);
  \path[arrow_style] (u) edge (w);
  \path[arrow_style] (w) edge (b1);
  \path[arrow_style] (u) edge (a1);
  \path[arrow_style] (a1) edge (a2);
  \path[arrow_style] (a2) edge (a3);
  \path[arrow_style] (a3) edge (w);
  \draw (-1,-0.5) node {\textcolor{blue}{\large\textbf{4}}};
   \draw (1,-0.5) node {\textcolor{blue}{\large\textbf{5}}};
   \draw (2,-0.5) node {\textcolor{blue}{\large\textbf{1}}};
   \draw (4,-0.5) node {\textcolor{blue}{\large\textbf{3}}};
  \draw (-0.5,2) node {\textcolor{blue}{\large\textbf{3}}};
  \draw (2.5,2) node {\textcolor{blue}{\large\textbf{2}}};
  \draw (-1.5,3.3) node {\textcolor{blue}{\large\textbf{2}}};
  \draw (1,5.1) node {\textcolor{blue}{\large\textbf{5}}};
  \draw (3.5,3.3) node {\textcolor{blue}{\large\textbf{1}}};
\draw[->] (4.3,2) -- (5.7,2);
\draw (5,2.5) node {$\cycle$};
\end{tikzpicture}\quad
\begin{tikzpicture}[
  scale=0.8, 
  transform shape, 
  baseline=(current bounding box.center), 
  vertex_style/.style={circle, draw, fill=gray!10, minimum size=0.55cm, inner sep=0pt},
  arrow_style/.style={-{Stealth[length=3.0mm, width=2mm]}, thick}
]
 \node[vertex_style] (b2) at (-1,0) {$b_2$};
  \node[vertex_style] (u) at (0,2) {$u$};
  \node[vertex_style] (w) at (2,2) {$w$};
  \node[vertex_style] (b1) at (1,0) {$b_1$};
  \node[vertex_style] (a1) at (-1, 3.3) {$a_1$};
  \node[vertex_style] (a2) at (1, 4.6) {$a_2$};
  \node[vertex_style] (a3) at (3, 3.3) {$a_3$};
  \node[vertex_style] (c1) at (4,0) {$c_1$};
  \node[vertex_style] (c2) at (2,0) {$c_2$};
  \path[arrow_style] (b1) edge (b2);
  \path[arrow_style] (b2) edge (u);
  \path[arrow_style] (c2) edge (u);
   \path[arrow_style] (c1) edge (c2);
  \path[arrow_style] (w) edge (c1);
  \path[arrow_style] (u) edge (w);
  \path[arrow_style] (w) edge (b1);
  \path[arrow_style] (u) edge (a1);
  \path[arrow_style] (a1) edge (a2);
  \path[arrow_style] (a2) edge (a3);
  \path[arrow_style] (a3) edge (w);
  \draw (-1,-0.5) node {\textcolor{blue}{\large\textbf{3}}};
   \draw (1,-0.5) node {\textcolor{blue}{\large\textbf{4}}};
   \draw (2,-0.5) node {\textcolor{blue}{\large\textbf{5}}};
   \draw (4,-0.5) node {\textcolor{blue}{\large\textbf{2}}};
  \draw (-0.5,2) node {\textcolor{blue}{\large\textbf{2}}};
  \draw (2.5,2) node {\textcolor{blue}{\large\textbf{1}}};
  \draw (-1.5,3.3) node {\textcolor{blue}{\large\textbf{1}}};
  \draw (1,5.1) node {\textcolor{blue}{\large\textbf{4}}};
  \draw (3.5,3.3) node {\textcolor{blue}{\large\textbf{5}}};
\end{tikzpicture}
    \caption{Example of $\cycle$: from $\kappa$ (left) to $\cycle(\kappa)$ (right).}
    \label{fig:cycle}
\end{figure}

 \begin{defn}
     For any oriented graph $\G$, define the map $\cycle\colon \mathcal{C}(\G)\to \mathcal{C}(\G)$ as follows. Suppose $\kappa\in\mathcal{C}(\G)$ has maximal color $t$. Construct $\cycle(\kappa)$ by reducing the value of all colors by $1$, then changing all $0$'s to $t$'s.
\end{defn}
An example of $\cycle$ is given in Figure~\ref{fig:cycle}. It is clear from the definition that $\cycle$ is a bijection. The following lemma gives a sufficient condition to prove that $\cycle$ is ascent-preserving.

\begin{lem}\label{lem:necess-cycle-asc}
    Suppose  $\kappa\in \mathcal{C}(\G)$, and for every $v\in \kappa^{-1}\{1\}$, we have $\din{v}=\dout{v}$. Then $\asc(\kappa)=\asc(\cycle(\kappa))$. 
\end{lem}
\begin{proof}
    For all edges both of whose endpoints have colors other than 1, the only change is that the color of each vertex is reduced by $1$, which preserves the relative orders of the vertices and hence the number of ascents. Otherwise, for each $v\in \kappa^{-1}\{1\}$, since $v$ is colored by the smallest number $1$, it forms $\dout{v}$ ascents from outgoing edges. When the color of $v$ is changed to the largest number $t$, it contributes $\din{v}$ ascents from incoming edges. By the assumption $\din{v}=\dout{v}$, $\cycle$ preserves the number of ascents within the edges incident to $v$. Therefore, the number of ascents is also preserved within the set of edges incident to vertices colored $1$. 
\end{proof}

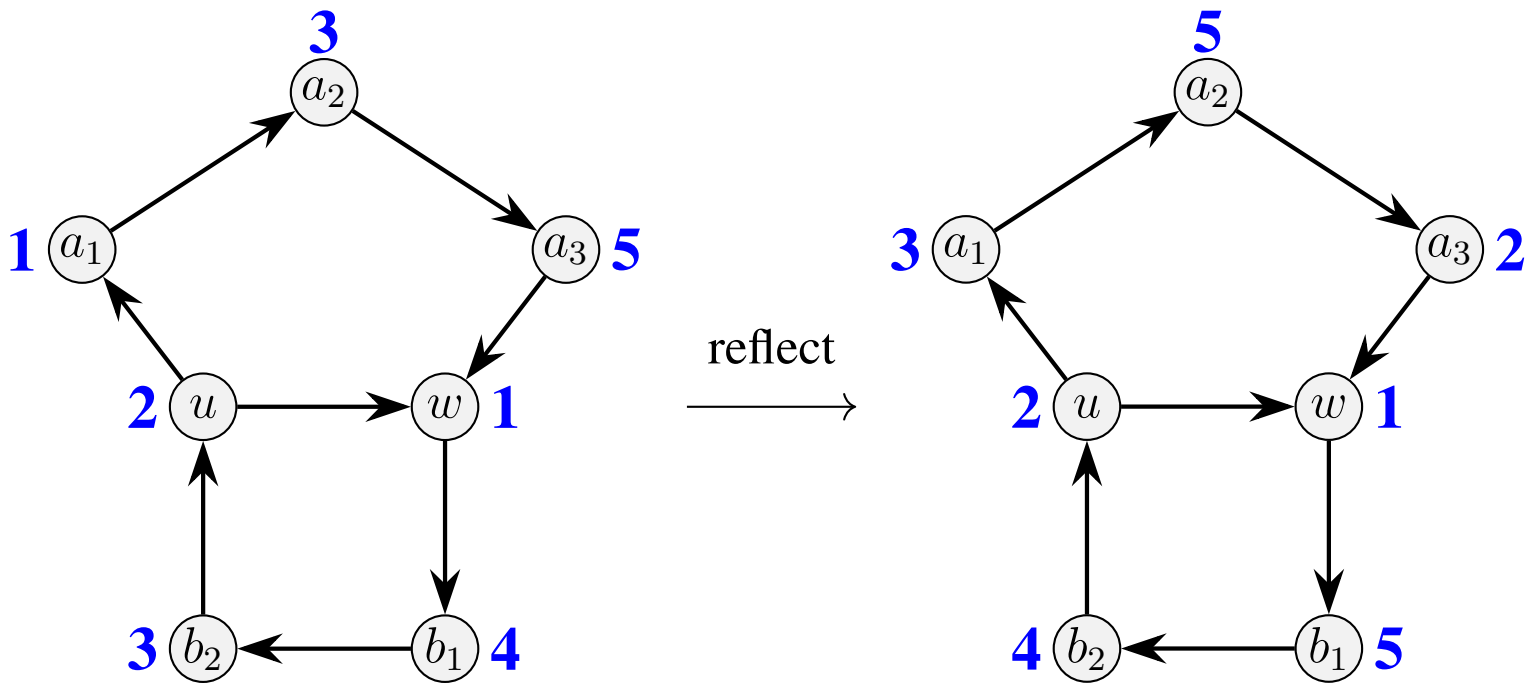
\begin{figure}[htbp]
    \centering
\begin{tikzpicture}[
  scale=0.8, 
  transform shape, 
  baseline=(current bounding box.center), 
  vertex_style/.style={circle, draw, fill=gray!10, minimum size=0.55cm, inner sep=0pt},
  arrow_style/.style={-{Stealth[length=3.0mm, width=2mm]}, thick}
]
  \node[vertex_style] (b2) at (0,0) {$b_2$};
  \node[vertex_style] (u) at (0,2) {$u$};
  \node[vertex_style] (w) at (2,2) {$w$};
  \node[vertex_style] (b1) at (2,0) {$b_1$};
  \node[vertex_style] (a1) at (-1, 3.3) {$a_1$};
  \node[vertex_style] (a2) at (1, 4.6) {$a_2$};
  \node[vertex_style] (a3) at (3, 3.3) {$a_3$};
  \path[arrow_style] (b1) edge (b2);
  \path[arrow_style] (b2) edge (u);
  \path[arrow_style] (u) edge (w);
  \path[arrow_style] (w) edge (b1);
  \path[arrow_style] (u) edge (a1);
  \path[arrow_style] (a1) edge (a2);
  \path[arrow_style] (a2) edge (a3);
  \path[arrow_style] (a3) edge (w);
  \draw (-0.5,0) node {\textcolor{blue}{\large\textbf{3}}};
  \draw (-0.5,2) node {\textcolor{blue}{\large\textbf{2}}};
  \draw (2.5,2) node {\textcolor{blue}{\large\textbf{1}}};
  \draw (2.5,0) node {\textcolor{blue}{\large\textbf{4}}};
  \draw (-1.5,3.3) node {\textcolor{blue}{\large\textbf{1}}};
  \draw (1,5.1) node {\textcolor{blue}{\large\textbf{3}}};
  \draw (3.5,3.3) node {\textcolor{blue}{\large\textbf{5}}};
  \draw[->] (4,2) -- (5.4,2);
\draw (4.7,2.5) node {$\reflect$};
\end{tikzpicture}
\begin{tikzpicture}[
  scale=0.8, 
  transform shape, 
  baseline=(current bounding box.center), 
  vertex_style/.style={circle, draw, fill=gray!10, minimum size=0.55cm, inner sep=0pt},
  arrow_style/.style={-{Stealth[length=3.0mm, width=2mm]}, thick}
]
  \node[vertex_style] (b2) at (0,0) {$b_2$};
  \node[vertex_style] (u) at (0,2) {$u$};
  \node[vertex_style] (w) at (2,2) {$w$};
  \node[vertex_style] (b1) at (2,0) {$b_1$};
  \node[vertex_style] (a1) at (-1, 3.3) {$a_1$};
  \node[vertex_style] (a2) at (1, 4.6) {$a_2$};
  \node[vertex_style] (a3) at (3, 3.3) {$a_3$};
  \path[arrow_style] (b1) edge (b2);
  \path[arrow_style] (b2) edge (u);
  \path[arrow_style] (u) edge (w);
  \path[arrow_style] (w) edge (b1);
  \path[arrow_style] (u) edge (a1);
  \path[arrow_style] (a1) edge (a2);
  \path[arrow_style] (a2) edge (a3);
  \path[arrow_style] (a3) edge (w);
  \draw (-0.5,0) node {\textcolor{blue}{\large\textbf{4}}};
  \draw (-0.5,2) node {\textcolor{blue}{\large\textbf{2}}};
  \draw (2.5,2) node {\textcolor{blue}{\large\textbf{1}}};
  \draw (2.5,0) node {\textcolor{blue}{\large\textbf{5}}};
  \draw (-1.5,3.3) node {\textcolor{blue}{\large\textbf{3}}};
  \draw (1,5.1) node {\textcolor{blue}{\large\textbf{5}}};
  \draw (3.5,3.3) node {\textcolor{blue}{\large\textbf{2}}};
\end{tikzpicture}
    \caption{Example of $\reflect$: from $\kappa$ (left) to $\reflect(\kappa)$ (right).}
    \label{fig:reflect}
\end{figure}

\begin{defn}
   For any (extended) chorded cycle $\G$, define $\reflect \colon \mathcal{C}(\G)\to \mathcal{C}(\G)$ as follows.  Let $\kappa\in \mathcal{C}(\G)$ be a coloring with maximal color $t$. Construct $\reflect(\kappa)$ by 
    \begin{enumerate}
        \item Reflecting $\kappa$ \emph{horizontally}, that is, coloring $a_j$ by $\kappa(a_{\alpha+1-j})$, coloring $b_j$ by $\kappa(b_{\beta+1-j})$, and coloring $c_j$ by $\kappa(c_{\gamma+1-j})$ for all possible $j$'s, and swapping the colorings of $u$ and $w$.  
        \item Swapping all $1$'s and $2$'s.
        \item Replacing the color $a$ by $t+3-a$ for each $3\leq a\leq t$.
    \end{enumerate}
\end{defn}
This map is an involution since each step in $\reflect$ is an involution and the three steps commute. See Figure~\ref{fig:reflect} for an example of $\reflect$. 

Every  $\kappa\in\mathcal{C}(\G)$ partitions the set of edges of $\G$ into three sets based on the colors of the endpoints: $E_1(\kappa)$ is the set of edges that have both endpoints colored by $1$ or $2$, $E_2(\kappa)$ is the set of edges that have both endpoints colored between $3$ and $t$, and $E_3(\kappa)$ consists of edges with exactly one endpoint colored by $1$ or $2$. We classify edges in $E_3(\kappa)$ based on which endpoint is colored by $1$ or $2$. Specifically, we say that an edge $e=(v_1,v_2)$ in $E_3(\kappa)$ is \emph{tail-colored} (resp. \emph{head-colored}) if its unique vertex colored by $1$ or $2$ is the tail $v_1$ (resp. the head $v_2$). For instance, in the graph on the left of Figure~\ref{fig:reflect}, $(a_1, a_2)$ is tail-colored and $(b_2, u)$ is head-colored. Observe that a tail-colored edge always contributes an ascent, while a head-colored edge contributes a descent. 

The following lemma gives a sufficient condition for $\reflect$ to be ascent-preserving.

\begin{lem}\label{lem:necess-reflect asc}
      Given $\kappa\in \mathcal{C}(\G)$,  suppose that the number of tail-colored edges is equal to the number of head-colored edges. Then $\asc(\kappa)=\asc(\reflect(\kappa))$. 
\end{lem}
\begin{proof}
    Assume $e\in E_1(\kappa)$, and it is sent to a new edge $e'$ under the map $\reflect$. The horizontal reflection followed by swapping $1$ and $2$ preserves the relative order of colors of the endpoints. Therefore, $e$ contributes to $\asc(\kappa)$ if and only if $e'$ contributes to $\asc(\reflect(\kappa))$. Hence $\reflect$ preserves the ascents in $E_1(\kappa)$. Similarly, for $e\in E_2(\kappa)$,  $e$ contributes to $\asc(\kappa)$ if and only if its image under $\reflect$ contributes to $\asc(\reflect(\kappa))$, and so $\reflect$ preserves the ascents in $E_2(\kappa)$.

    For each $e\in E_3(\kappa)$, the first step in $\reflect$ maps $e$ to an edge whose head and tail receive the colors of the tail and head of $e$, respectively. This is followed by the second and third steps in $\reflect$ that maintain the relative order of the endpoint colors. Therefore, every $e\in E_3(\kappa)$ changes from being an ascent to a descent, or vice versa, under $\reflect$. By the assumption of having the same number of tail- and head-colored edges, $\reflect$ preserves the number of ascents in $E_3(\kappa)$.
\end{proof}

\subsection{Chorded cycles}\label{subsec:chorded_cycles}

Suppose $\G$ is a chorded cycle. We aim to show that $\G$ is symmetric.

\begin{lem}\label{lem:cycle-aspre}
      For $j>1$, $\cycle\colon L_{j,j+1}(\G)\to L_{j-1,j}(\G)$ is an ascent-preserving bijection.
\end{lem}  
\begin{proof}
    By Lemma~\ref{lem:necess-cycle-asc} it suffices to show that for every $\kappa\in L_{j,j+1}(\G)$ and $v\in \kappa^{-1}\{1\}$, $\din{v}=\dout{v}$. Observe that $\kappa(u),\kappa(w)\geq j>1$, so neither $u$ nor $w$ is in $\kappa^{-1}\{1\}$. Equivalently, $\kappa^{-1}\{1\}\subseteq V\setminus \{u,w\}$. Moreover, $\din{v}=\dout{v}=1$ for every $v\in V\setminus \{u,w\}$.
\end{proof}

\begin{lem}\label{lem:reflect-aspre}
    The map $\reflect \colon L_{1,2}(\G)\to L_{1,2}(\G)$ is an ascent-preserving involution.
\end{lem}
\begin{proof}
According to Lemma~\ref{lem:necess-reflect asc}, it suffices to show that for every $\kappa\in L_{1,2}(\G)$, the number of tail-colored edges is equal to the number of head-colored edges. Notice that the requirement $\kappa\in L_{1,2}(\G)$ guarantees that $(u,w)$ is not a tail- or head-colored edge. Moreover, in both cycles $A$ and $B$, the tail-colored edges naturally pair up with head-colored edges. To see this, consider the directed path $u\to a_1\to \cdots \to a_{\alpha}\to w$. Since $u$ and $w$ are colored $1$ and $2$, the edges of  $E_3(\kappa)$ on this path alternate between being tail-colored and head-colored. In more detail, if there are no elements of $E_3(\kappa)$ on this path, then the equality is immediate.  Otherwise, since $\kappa(u) \in \{1,2\}$, the first element of $E_3(\kappa)$ on this path will be tail-colored. The next vertex colored 1 or 2 on this path must have its incoming edge being head-colored. Continuing in this manner, if we encounter another element of $E_3(\kappa)$ before reaching $w$, this must be a tail-colored edge. Since $\kappa(w) \in \{1,2\}$, the last element must be head-colored.  The same reasoning applies to $B$. Hence the number of tail-colored edges is equal to that of head-colored edges in $\G$.
\end{proof}

We now prove that any chorded cycle is symmetric.

\begin{proof}[Proof of Theorem~\ref{thm:intro:cycle-chord}]
We will prove this using an ascent-preserving bijection on colorings that swaps the number of occurrences of the colors $i$ and $i+1$, where the construction of the bijection is different on $K_{i,i+1}(\G)$ and $L_{i,i+1}(\G)$.

Note that for $\kappa \in K_{i,i+1}(\G)$, each connected component of $\G_{i,i+1}$ is a directed path, so we can use the Shareshian--Wachs involution $\psi_i$ from Subsection~\ref{subsec:involution}.
The bijection on $L_{i,i+1}(\G)$ is a composition of several ascent-preserving bijections, given by
\[
(\cycle^{-1})^{i-1}\circ (\psi_3)(\psi_4\psi_3)(\psi_5\psi_4\psi_3)\cdots(\psi_{t-1}\cdots\psi_3)\circ\,\reflect\circ\, \cycle^{i-1}.
\]
This composition is designed to switch the number of occurrences of the colors $i$ and $i+1$ in an ascent-preserving manner, using the previous two lemmas. Let us look at the composition of maps in depth. Suppose $\kappa\in L_{i,i+1}(\G)$ has content $(c_1,\ldots,c_t)$. We first apply $\cycle$ to $\kappa$ exactly $i-1$ times. The resulting coloring is in $L_{1,2}(\G)$ and has content
 \[ (c_i,c_{i+1},c_{i+2},\ldots,c_t,c_1,\ldots,c_{i-1}).
 \]
 Then applying $\reflect$, the result is still in $L_{1,2}(\G)$ but has content 
 \[
 (c_{i+1},c_i,c_{i-1},\ldots,c_1,c_t,\ldots,c_{i+2}).
 \]
 
 Observe that in this case, the $(s,s+1)$-colored subgraph is a disjoint union of directed paths for $3 \le s < t$ since it contains neither $u$ nor $w$, 
 so the transposition $\psi_s$ can be applied in an ascent-preserving manner. Now applying the composition of transpositions 
 \[
 (\psi_3)(\psi_4\psi_3)(\psi_5\psi_4\psi_3)\cdots(\psi_{t-1}\cdots\psi_3)
 \]
 produces a coloring in $L_{1,2}(\G)$ with content
 \[(c_{i+1},c_i,c_{i+2},\ldots,c_t,c_1,\ldots,c_{i-1}).\]
 Finally, apply $\cycle^{-1}$ exactly $i-1$ times to obtain a coloring in $L_{i,i+1}(\G)$ that has content $(c_1,\ldots,c_{i-1},c_{i+1},c_i,c_{i+2},\dots,c_t)$. This shows that the map is well-defined and it swaps the number of occurrences of the colors $i$ and $i+1$.

It follows from Lemma~\ref{lem:cycle-aspre} and Lemma~\ref{lem:reflect-aspre} that this map is an ascent-preserving bijection. The existence of such a bijection proves that the CQF of $\G$ is symmetric.
\end{proof}

\subsection{Extended chorded cycles}\label{subsec:extended_chorded}

In general, extended chorded cycles are not necessarily symmetric. For example, when $A, B, C$ are all $4$-cycles, the CQF is not symmetric. However, when $C$ is a $3$-cycle, we can prove that the corresponding CQF is symmetric.

The next three lemmas hold for any extended chorded cycle $\G$.

\begin{lem}\label{lem:ex-cycle-aspre}
     The map $\cycle\colon\mathcal{C}(\G)\to \mathcal{C}(\G)$ is an ascent-preserving bijection.
\end{lem}

\begin{proof}
    By Lemma~\ref{lem:necess-cycle-asc}, it suffices to show that  for every $\kappa\in \mathcal{C}(\G)$ and $v\in \kappa^{-1}\{1\}$, $\din{v}=\dout{v}$. In fact, for every $v\in V\setminus\{u,w\}$, $\din{v}=\dout{v}=1$; and for $v\in \{u,w\}$, $\din{v}=\dout{v}=2$. Hence the condition $\din{v}=\dout{v}$ holds for all vertices in $\G$, and so in $\kappa^{-1}\{1\}$ in particular.
\end{proof}

\begin{lem}\label{lem:ex1-reflect-aspre}
    The map $\reflect \colon L_{1,2}(\G)\to L_{1,2}(\G)$ is an ascent-preserving involution.
\end{lem}
\begin{proof}
    Recall from the proof for chorded cycles (Lemma~\ref{lem:reflect-aspre}) that each $\kappa\in L_{1,2}(\G)$ has the same number of tail-colored and head-colored edges in each cycle $A$ and $B$. Similarly, the numbers of tail-colored edges and head-colored edges are also the same in $C$. By Lemma~\ref{lem:necess-reflect asc}, $\reflect$ is ascent-preserving on $L_{1,2}(\G)$.
\end{proof}

Suppose $\G$ is an extended chorded cycle. Let $N_{i,i+1}(\G)$ be the set of colorings such that either:
\begin{enumerate}
    \item $(w,c_1)\in\G_{i,i+1}$ and $u \not\in \G_{i,i+1}$, or
    \item $w\not\in \G_{i,i+1}$ and $(c_\gamma, u) \in\G_{i,i+1}$.
\end{enumerate}
It follows that $N_{i,i+1}(\G)\subseteq K_{i,i+1}(\G)$.

\begin{lem}\label{lem:ex2-reflect-aspre}
    The map $\reflect \colon N_{1,2}(\G)\to N_{1,2}(\G)$ is an ascent-preserving involution.
\end{lem}

\begin{proof}
    Again by Lemma~\ref{lem:necess-reflect asc}, it suffices to show that the number of tail-colored edges equals that of head-colored edges.  For each $\kappa\in N_{1,2}(\G)$, let $X$ denote the connected component of $\G_{1,2}$ that contains $u$ or $w$ (but not both), and observe that all other connected components of $\G_{1,2}$ are directed paths.  We will give the proof for the case that $X$ contains $(c_\gamma,u)$, and the proof for $X$ containing $(w,c_1)$ is similar. 
    
    Each head- or tail-colored edge has exactly one endpoint in $\G_{1,2}$, so we count these edges according to where they connect to $\G_{1,2}$.  Each connected component of $\G_{1,2}$ besides $X$ is connected in this way to exactly one tail-colored edge and one head-colored edge. As for $X$, it connects to the tail-colored edge $(u,w)$, 
    one tail-colored edge in $A$, one head-colored edge in $B$, and one head-colored edge in $C$.
    Hence, the total number of tail-colored edges matches the total number of head-colored edges.
\end{proof}

\begin{thm}\label{thm:extended-cycle-chord}
    Every extended chorded cycle with at least one directed 3-cycle is symmetric.
\end{thm}
\begin{proof}
   Let $\G$ denote an extended chorded cycle with  $C$ being a directed 3-cycle. Observe that for $\kappa\in K_{i,i+1}(\G)\setminus N_{i,i+1}(\G)$,
     each connected component of $\G_{i,i+1}$ is a directed path, so we can use the involution $\psi_i$\,. 
     For $L_{i,i+1}(\G)\cup N_{i,i+1}(\G)$, we use the same bijection defined for chorded cycles, which is a composition of several bijections:
\[
(\cycle^{-1})^{i-1}\circ (\psi_3)(\psi_4\psi_3)(\psi_5\psi_4\psi_3)\cdots(\psi_{t-1}\cdots\psi_3)\circ\,\reflect\circ\, \cycle^{i-1}.
\]
This is well-defined since for any $\kappa\in L_{i,i+1}(\G)\cup N_{i,i+1}(\G)$, the coloring $\reflect\circ\, \cycle^{i-1}(\kappa)$ will have two vertices $v_1$ and $v_2$ in $C$ colored by $1$ and $2$ respectively.  Therefore, for $3\leq s<t$, the $(s,s+1)$-colored subgraph is then a subgraph of $\G - \{v_1, v_2\}$.  The assumption of $C$ being a $3$-cycle guarantees that $\G - \{v_1, v_2\}$ is a disjoint union of directed paths, and hence the $(s,s+1)$-colored subgraph is too.  Thus, the transpositions $\psi_s$ (for $3\leq s < t$) can be applied in an ascent-preserving manner.
Similarly to the proof of Theorem~\ref{thm:intro:cycle-chord}, one can show that the map swaps the number of occurrences of the colors $i$ and $i+1$, while preserving the number of occurrences of all other colors.
It follows from Lemmas~\ref{lem:ex-cycle-aspre},~\ref{lem:ex1-reflect-aspre}, and~\ref{lem:ex2-reflect-aspre} that this map is an ascent-preserving bijection. Hence the CQF of $\G$ is symmetric.
\end{proof}

\begin{rmk}
It is worth noting why the proof above does not work for a general extended chorded cycle, that is, when $B$ and $C$ both have four or more edges. In that case, the maps $\cycle$ and $\reflect$ can still be defined in an ascent-preserving way, but the transposition $\psi_3$ in the composition might fail to preserve the ascent statistic. Recall that $\psi_3$ is guaranteed to be ascent-preserving if the $(3,4)$-colored subgraph is a disjoint union of directed paths. In the case where both $B$ and $C$ have four or more edges, for $\kappa\in N_{i,i+1}(\G)$, the $(3,4)$-colored subgraph of $\reflect\circ\, \cycle^{i-1}(\kappa)$ may have claws, so $\psi_3$ does not always preserve the ascent statistic.

An example is given below. The leftmost coloring $\kappa$ has $(c_2,u)\in\G_{2,3}$ but $w\not\in\G_{2,3}$, so $\kappa\in N_{2,3}(\G)$.  The rightmost graph has $4$ ascents and its $(3,4)$-colored subgraph has its colors in magenta. After applying $\psi_3$, which is essentially swapping the colors $3$ and $4$, the resulting coloring has $6$ ascents.
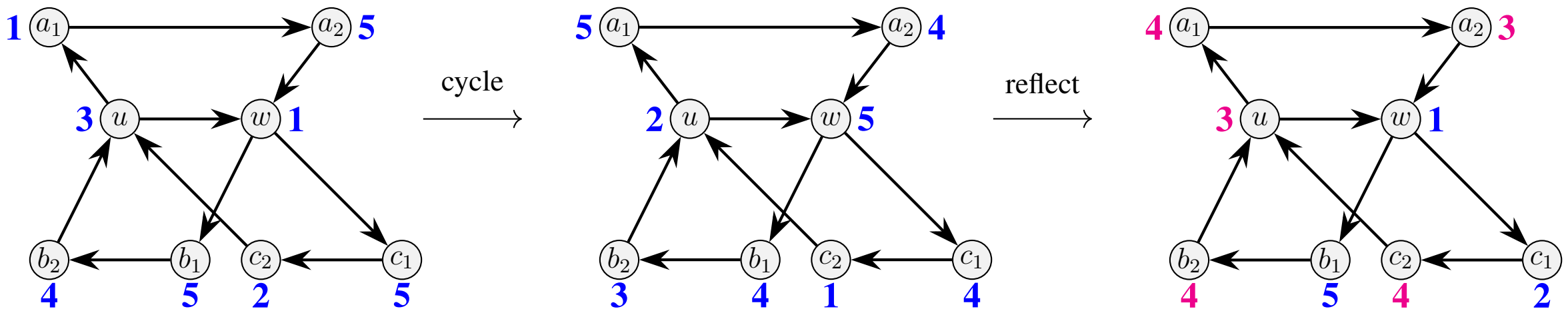
\begin{figure}[htbp]
    \centering
\begin{tikzpicture}[
  scale=0.7, 
  transform shape, 
  baseline=(current bounding box.center), 
  vertex_style/.style={circle, draw, fill=gray!10, minimum size=0.55cm, inner sep=0pt},
  arrow_style/.style={-{Stealth[length=3.0mm, width=2mm]}, thick}
]
  \node[vertex_style] (b2) at (-1,0) {$b_2$};
  \node[vertex_style] (u) at (0,2) {$u$};
  \node[vertex_style] (w) at (2,2) {$w$};
  \node[vertex_style] (b1) at (1,0) {$b_1$};
  \node[vertex_style] (a1) at (-1, 3.3) {$a_1$};
  \node[vertex_style] (a2) at (3, 3.3) {$a_2$};
  \node[vertex_style] (c1) at (4,0) {$c_1$};
  \node[vertex_style] (c2) at (2,0) {$c_2$};
  \path[arrow_style] (b1) edge (b2);
  \path[arrow_style] (b2) edge (u);
  \path[arrow_style] (c2) edge (u);
   \path[arrow_style] (c1) edge (c2);
  \path[arrow_style] (w) edge (c1);
  \path[arrow_style] (u) edge (w);
  \path[arrow_style] (w) edge (b1);
  \path[arrow_style] (u) edge (a1);
  \path[arrow_style] (a1) edge (a2);
  \path[arrow_style] (a2) edge (w);
  \draw (-1,-0.5) node {\textcolor{blue}{\large\textbf{4}}};
   \draw (1,-0.5) node {\textcolor{blue}{\large\textbf{5}}};
   \draw (2,-0.5) node {\textcolor{blue}{\large\textbf{2}}};
   \draw (4,-0.5) node {\textcolor{blue}{\large\textbf{5}}};
  \draw (-0.5,2) node {\textcolor{blue}{\large\textbf{3}}};
  \draw (2.5,2) node {\textcolor{blue}{\large\textbf{1}}};
  \draw (-1.5,3.3) node {\textcolor{blue}{\large\textbf{1}}};
  \draw (3.5,3.3) node {\textcolor{blue}{\large\textbf{5}}};
\draw[->] (4.3,2) -- (5.7,2);
\draw (5,2.5) node {$\cycle$};
\end{tikzpicture}\quad
\begin{tikzpicture}[
  scale=0.7, 
  transform shape, 
  baseline=(current bounding box.center), 
  vertex_style/.style={circle, draw, fill=gray!10, minimum size=0.55cm, inner sep=0pt},
  arrow_style/.style={-{Stealth[length=3.0mm, width=2mm]}, thick}
]
 \node[vertex_style] (b2) at (-1,0) {$b_2$};
  \node[vertex_style] (u) at (0,2) {$u$};
  \node[vertex_style] (w) at (2,2) {$w$};
  \node[vertex_style] (b1) at (1,0) {$b_1$};
  \node[vertex_style] (a1) at (-1, 3.3) {$a_1$};
  \node[vertex_style] (a2) at (3, 3.3) {$a_2$};
  \node[vertex_style] (c1) at (4,0) {$c_1$};
  \node[vertex_style] (c2) at (2,0) {$c_2$};
  \path[arrow_style] (b1) edge (b2);
  \path[arrow_style] (b2) edge (u);
  \path[arrow_style] (c2) edge (u);
   \path[arrow_style] (c1) edge (c2);
  \path[arrow_style] (w) edge (c1);
  \path[arrow_style] (u) edge (w);
  \path[arrow_style] (w) edge (b1);
  \path[arrow_style] (u) edge (a1);
  \path[arrow_style] (a1) edge (a2);
  \path[arrow_style] (a2) edge (w);
  \draw (-1,-0.5) node {\textcolor{blue}{\large\textbf{3}}};
   \draw (1,-0.5) node {\textcolor{blue}{\large\textbf{4}}};
   \draw (2,-0.5) node {\textcolor{blue}{\large\textbf{1}}};
   \draw (4,-0.5) node {\textcolor{blue}{\large\textbf{4}}};
  \draw (-0.5,2) node {\textcolor{blue}{\large\textbf{2}}};
  \draw (2.5,2) node {\textcolor{blue}{\large\textbf{5}}};
  \draw (-1.5,3.3) node {\textcolor{blue}{\large\textbf{5}}};
  \draw (3.5,3.3) node {\textcolor{blue}{\large\textbf{4}}};
  \draw[->] (4.3,2) -- (5.7,2);
\draw (5,2.5) node {$\reflect$};
\end{tikzpicture}\quad
\begin{tikzpicture}[
  scale=0.7, 
  transform shape, 
  baseline=(current bounding box.center), 
  vertex_style/.style={circle, draw, fill=gray!10, minimum size=0.55cm, inner sep=0pt},
  arrow_style/.style={-{Stealth[length=3.0mm, width=2mm]}, thick}
]
 \node[vertex_style] (b2) at (-1,0) {$b_2$};
  \node[vertex_style] (u) at (0,2) {$u$};
  \node[vertex_style] (w) at (2,2) {$w$};
  \node[vertex_style] (b1) at (1,0) {$b_1$};
  \node[vertex_style] (a1) at (-1, 3.3) {$a_1$};
  \node[vertex_style] (a2) at (3, 3.3) {$a_2$};
  \node[vertex_style] (c1) at (4,0) {$c_1$};
  \node[vertex_style] (c2) at (2,0) {$c_2$};
  \path[arrow_style] (b1) edge (b2);
  \path[arrow_style] (b2) edge (u);
  \path[arrow_style] (c2) edge (u);
   \path[arrow_style] (c1) edge (c2);
  \path[arrow_style] (w) edge (c1);
  \path[arrow_style] (u) edge (w);
  \path[arrow_style] (w) edge (b1);
  \path[arrow_style] (u) edge (a1);
  \path[arrow_style] (a1) edge (a2);
  \path[arrow_style] (a2) edge (w);
  \draw (-1,-0.5) node {\textcolor{magenta}{\large\textbf{4}}};
   \draw (1,-0.5) node {\textcolor{blue}{\large\textbf{5}}};
   \draw (2,-0.5) node {\textcolor{magenta}{\large\textbf{4}}};
   \draw (4,-0.5) node {\textcolor{blue}{\large\textbf{2}}};
  \draw (-0.5,2) node {\textcolor{magenta}{\large\textbf{3}}};
  \draw (2.5,2) node {\textcolor{blue}{\large\textbf{1}}};
  \draw (-1.5,3.3) node {\textcolor{magenta}{\large\textbf{4}}};
  \draw (3.5,3.3) node {\textcolor{magenta}{\large\textbf{3}}};
\end{tikzpicture}
\label{fig:1}
\end{figure}

There is another reason why it might be difficult to adapt the proof above to the case where the lengths of $B$ and $C$ are arbitrary: our preliminary computations have failed to find a symmetric extended chorded cycle where $B$ and $C$ both have at least four edges.
\end{rmk}

\section{Classifying symmetric acyclic unicycles}\label{sec:unicycle}

For oriented graphs whose underlying graph is a tree, it is known that directed paths are the only symmetric ones; see \cite{AAESvWW25} for the oriented path case and \cite{GPS24} for the general case. In this section, we study the next natural case: acyclic oriented graphs whose underlying undirected graph is connected and has exactly one cycle. If instead the unique cycle is directed, then $\G$ is not acyclic and the machinery of~\cite{GPS24} no longer applies. In our companion paper~\cite{As+26b}, we use condensation graphs to show that the directed cycle itself is the only symmetric possibility.

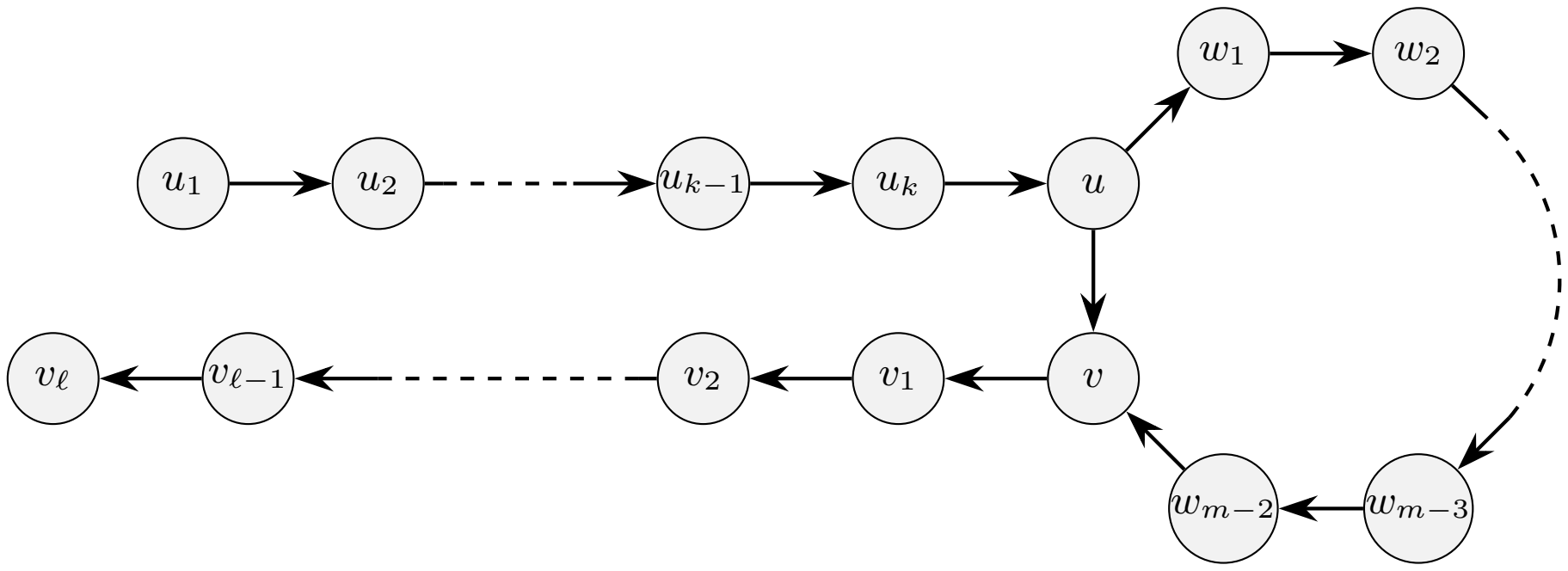
\begin{figure}[htbp]
\begin{tikzpicture}[
  scale=1.0, 
  transform shape, 
  baseline=(current bounding box.center), 
  vertex_style/.style={circle, draw, fill=gray!10, minimum size=0.7cm, inner sep=0pt, font=\scriptsize},
  arrow_style/.style={-{Stealth[length=3.0mm, width=2mm]}, thick}
]
  \node[vertex_style] (v) at (0,0) {$v$};
  \node[vertex_style] (u) at (0,1.5) {$u$};
  \draw[arrow_style] (u) -- (v);
  \node[vertex_style] (uk) at (-1.5,1.5) {$u_k$};
  \node[vertex_style] (ukminus1) at (-3,1.5) {$u_{k-1}$};
  \node[vertex_style] (u2) at (-5.5,1.5) {$u_2$};
  \node[vertex_style] (u1) at (-7,1.5) {$u_1$};
  \draw[arrow_style] (uk) -- (u);
  \draw[arrow_style] (ukminus1) -- (uk);
  \draw[arrow_style] (-4,1.5) -- (ukminus1);
  \draw[thick, dashed] (-5,1.5) -- (-4,1.5);
  \draw[thick] (u2) -- (-5,1.5);
  \draw[arrow_style] (u1) -- (u2);
  \node[vertex_style] (v1) at (-1.5,0) {$v_1$};
  \node[vertex_style] (v2) at (-3,0) {$v_2$};
  \node[vertex_style] (vlminus1) at (-6.5,0) {$v_{\ell-1}$};
  \node[vertex_style] (vl) at (-8,0) {$v_\ell$};
  \draw[arrow_style] (v) -- (v1);
  \draw[arrow_style] (v1) -- (v2);
  \draw[arrow_style] (-5.5,0) -- (vlminus1);
  \draw[thick, dashed] (-5.5,0) -- (-3.5,0);
  \draw[thick] (v2) -- (-3.5,0);
  \draw[arrow_style] (vlminus1) -- (vl);
  \node[vertex_style] (w1) at (1,2.5) {$w_1$};
  \node[vertex_style] (w2) at (2.5,2.5) {$w_2$};
  \node[vertex_style] (wmminus2) at (1,-1) {$w_{m-2}$};
  \node[vertex_style] (wmminus3) at (2.5,-1) {$w_{m-3}$};
  \draw[arrow_style] (u) -- (w1);
  \draw[arrow_style] (w1) -- (w2);
  \draw[arrow_style] (wmminus3) -- (wmminus2);
  \draw[arrow_style] (wmminus2) -- (v);
  \draw[thick] (w2) -- (3.03,2.0);
  \draw[arrow_style] (3.2,-0.3) -- (wmminus3);
  \draw[dashed,thick] (3.2,-0.3) arc(-40:45:1.65);
\end{tikzpicture}
\caption{The general form of an acyclic oriented graph with a Hamiltonian path whose underlying undirected graph has exactly one cycle.}
\label{fig:acyclic_unicyclic}
\end{figure}

By \cite{GPS24}, every connected acyclic symmetric graph $\G$ has a Hamiltonian path. In the present acyclic unicyclic setting, this forces $\G$ to have the following form on $m+k+\ell$ vertices (see Figure~\ref{fig:acyclic_unicyclic}): an $m$-cycle oriented so that one edge is $u\to v$ and the remaining $m-1$ edges form a directed path from $u$ to $v$, together with a directed path of length $k\ge 0$ ending at $u$ and a directed path of length $\ell\ge 0$ starting at $v$. We call these directed paths \emph{legs} and, as is standard, the \emph{length} of a leg is its number of edges.

\begin{thm}\label{thm:acyclic-unicyclic}
Let $\G$ be an acyclic oriented graph whose underlying undirected graph is connected and has exactly one cycle. Using the notation above and in Figure~\ref{fig:acyclic_unicyclic}, $\G$ is symmetric if and only if one of the following holds:
\begin{enumerate}
\item $k=\ell=0$, meaning $\G$ is a directed cycle but with one edge reversed, or
\item $m=3$, meaning the cycle is a triangle.
\end{enumerate}
\end{thm}

\begin{proof}
The ``if'' direction follows from earlier results: for graphs in class (1), symmetry is proved in \cite{EllWac}. For graphs in class (2), there are no incoming or outgoing triples, so symmetry follows from Proposition~\ref{prop:ellzey}.

To prove the converse, we suppose that $k$ and $\ell$ are not both zero,  and $m \geq 4$, and let $n=m+k+\ell$ denote the number of vertices of $\G$. We will prove that $\G$ cannot be symmetric.

Our goal is to show that, for a suitable integer $b$, the coefficients of $M_{(b, 1^{n-b})}$ and $M_{(1,b, 1^{n-b-1})}$ in $\cqf$ are different, where $1^j$ denotes a sequence of $j$ copies of $1$. Throughout, we work with the involution $\psi_1$ on colorings of $\G$ defined in Subsection~\ref{subsec:involution}. 
Observe that $\psi_1$ sends colorings with content $(b, 1^{n-b})$ to colorings with content $(1,b, 1^{n-b-1})$. We will see that $\psi_1$ is ascent-preserving in many cases, and then study in detail the cases where it is not ascent-preserving. For ease of exposition, we divide the proof into several subsections.

\medskip\smallskip\noindent\textbf{The number of ascents on claw-free components.}  Consider a coloring $\kappa$ of $\G$ with content $(b, 1^{n-b})$ such that $\G_{1,2}$ is claw-free. Then we have several cases to consider.  On connected components of $\G_{1,2}$ that are single vertices or directed paths with 2 or 3 vertices, $\psi_1$ is ascent-preserving. Next, since $\kappa$ only uses the color 2 once, $\G_{1,2}$ cannot have a connected component consisting of a path with 4 or more vertices.  For the final claw-free cases, suppose a connected component of $\G_{1,2}$ is the outgoing triple $v \leftarrow u \rightarrow w_1$, so $\kappa(v) = \kappa(w_1) =1$ and $\kappa(u)=2$, following the notation of Figure~\ref{fig:acyclic_unicyclic}.  Applying $\psi_1$ causes the number of ascents to increase by 2.  These increases are canceled out in the following way.  Consider the coloring $\kappa'$ obtained from $\kappa$ by shifting all colors on the $m$-cycle by one position in the counter-clockwise direction.  We see that $\kappa'$ has the same content as $\kappa$, and is a coloring because $\G_{1,2}$ is claw-free.  But $\kappa'$ has two more ascents than $\kappa$ because the colors $1,2,1$ of $v \leftarrow u \rightarrow w_1$ have now moved to the incoming triple $w_{m-2} \rightarrow v \leftarrow u$, with the number of all other ascents/descents preserved.  Applying $\psi_1$ to $\kappa'$ causes the number of ascents to decrease by 2. Thus, after pairing each such $\kappa$ with the corresponding $\kappa'$, the net contribution is ascent-preserving under $\psi_1$.

\medskip\smallskip\noindent\textbf{The number of ascents on a claw component.}

\medskip\smallskip\noindent\textbf{The setup for claws.}
The remaining case, which requires much intricate work, is when $\G_{1,2}$ has a claw as a component.  There are two types: \\
\textbf{Type 1.}  The claw has vertices $\{u, v, u_k, w_1\}$, so $\kappa(v) = \kappa(u_k) = \kappa(w_1)=1$ and $\kappa(u)=2$.\\
\textbf{Type 2.}  The claw has vertices $\{u, v, v_1, w_{m-2}\}$, so $\kappa(u) = \kappa(v_1) = \kappa(w_{m-2})=1$ and $\kappa(v)=2$.\\
See Figure~\ref{fig:two_unicyclic_types} for a visualization of these types.  

\begin{figure}[htbp]
\begin{tikzpicture}[
  scale=0.8, 
  transform shape, 
  baseline=(current bounding box.center), 
  vertex_style/.style={circle, draw, fill=gray!10, minimum size=0.7cm, inner sep=0pt, font=\scriptsize},
  arrow_style/.style={-{Stealth[length=3.0mm, width=2mm]}, thick}
]
\begin{scope}
  \node[vertex_style] (v) at (0,0) {$v$};
  \node[vertex_style] (u) at (0,1.5) {$u$};
  \draw[arrow_style, line width=3pt, color=red] (u) -- (v);
  \node[vertex_style] (uk) at (-1.5,1.5) {$u_k$};
  \node[vertex_style] (ukminus1) at (-3,1.5) {$u_{k-1}$};
  \node[vertex_style] (u2) at (-5.5,1.5) {$u_2$};
  \node[vertex_style] (u1) at (-7,1.5) {$u_1$};
  \draw[arrow_style, line width=3pt, color=red] (uk) -- (u);
  \draw[arrow_style] (ukminus1) -- (uk);
  \draw[arrow_style] (-4,1.5) -- (ukminus1);
  \draw[thick, dashed] (-5,1.5) -- (-4,1.5);
  \draw[thick] (u2) -- (-5,1.5);
  \draw[arrow_style] (u1) -- (u2);
  \node[vertex_style] (v1) at (-1.5,0) {$v_1$};
  \node[vertex_style] (v2) at (-3,0) {$v_2$};
  \node[vertex_style] (vlminus1) at (-6.5,0) {$v_{\ell-1}$};
  \node[vertex_style] (vl) at (-8,0) {$v_\ell$};
  \draw[arrow_style] (v) -- (v1);
  \draw[arrow_style] (v1) -- (v2);
  \draw[arrow_style] (-5.5,0) -- (vlminus1);
  \draw[thick, dashed] (-5.5,0) -- (-3.5,0);
  \draw[thick] (v2) -- (-3.5,0);
  \draw[arrow_style] (vlminus1) -- (vl);
  \node[vertex_style] (w1) at (1,2.5) {$w_1$};
  \node[vertex_style] (w2) at (2.5,2.5) {$w_2$};
  \node[vertex_style] (wmminus2) at (1,-1) {$w_{m-2}$};
  \node[vertex_style] (wmminus3) at (2.5,-1) {$w_{m-3}$};
  \draw[arrow_style, line width=3pt, color=red] (u) -- (w1);
  \draw[arrow_style] (w1) -- (w2);
  \draw[arrow_style] (wmminus3) -- (wmminus2);
  \draw[arrow_style] (wmminus2) -- (v);
  \draw[thick] (w2) -- (3.03,2.0);
  \draw[arrow_style] (3.2,-0.3) -- (wmminus3);
  \draw[dashed,thick] (3.2,-0.3) arc(-40:45:1.65);
  \draw (0,-0.65) node {\textcolor{blue}{\Large\textbf{1}}};
    \draw (-1.5,2.15) node {\textcolor{blue}{\Large\textbf{1}}};
      \draw (1,3.15) node {\textcolor{blue}{\Large\textbf{1}}};
        \draw (0,2.15) node {\textcolor{purple}{\Large\textbf{2}}};
  \draw (-10,0.75) node {\Large\textbf{Type 1}};
\end{scope}

\begin{scope}[yshift=-5cm]
  \node[vertex_style] (v) at (0,0) {$v$};
  \node[vertex_style] (u) at (0,1.5) {$u$};
  \draw[arrow_style, line width=3pt, color=red] (u) -- (v);
  \node[vertex_style] (uk) at (-1.5,1.5) {$u_k$};
  \node[vertex_style] (ukminus1) at (-3,1.5) {$u_{k-1}$};
  \node[vertex_style] (u2) at (-5.5,1.5) {$u_2$};
  \node[vertex_style] (u1) at (-7,1.5) {$u_1$};
  \draw[arrow_style] (uk) -- (u);
  \draw[arrow_style] (ukminus1) -- (uk);
  \draw[arrow_style] (-4,1.5) -- (ukminus1);
  \draw[thick, dashed] (-5,1.5) -- (-4,1.5);
  \draw[thick] (u2) -- (-5,1.5);
  \draw[arrow_style] (u1) -- (u2);
  \node[vertex_style] (v1) at (-1.5,0) {$v_1$};
  \node[vertex_style] (v2) at (-3,0) {$v_2$};
  \node[vertex_style] (vlminus1) at (-6.5,0) {$v_{\ell-1}$};
  \node[vertex_style] (vl) at (-8,0) {$v_\ell$};
  \draw[arrow_style, line width=3pt, color=red] (v) -- (v1);
  \draw[arrow_style] (v1) -- (v2);
  \draw[arrow_style] (-5.5,0) -- (vlminus1);
  \draw[thick, dashed] (-5.5,0) -- (-3.5,0);
  \draw[thick] (v2) -- (-3.5,0);
  \draw[arrow_style] (vlminus1) -- (vl);
  \node[vertex_style] (w1) at (1,2.5) {$w_1$};
  \node[vertex_style] (w2) at (2.5,2.5) {$w_2$};
  \node[vertex_style] (wmminus2) at (1,-1) {$w_{m-2}$};
  \node[vertex_style] (wmminus3) at (2.5,-1) {$w_{m-3}$};
  \draw[arrow_style] (u) -- (w1);
  \draw[arrow_style] (w1) -- (w2);
  \draw[arrow_style] (wmminus3) -- (wmminus2);
  \draw[arrow_style, line width=3pt, color=red] (wmminus2) -- (v);
  \draw[thick] (w2) -- (3.03,2.0);
  \draw[arrow_style] (3.2,-0.3) -- (wmminus3);
  \draw[dashed,thick] (3.2,-0.3) arc(-40:45:1.65);
  \draw (0,-0.65) node {\textcolor{purple}{\Large\textbf{2}}};
    \draw (-1.5,-0.65) node {\textcolor{blue}{\Large\textbf{1}}};
      \draw (1,-1.70) node {\textcolor{blue}{\Large\textbf{1}}};
        \draw (0,2.15) node {\textcolor{blue}{\Large\textbf{1}}};
  \draw (-10,0.75) node {\Large\textbf{Type 2}};
\end{scope}
\end{tikzpicture}
\caption{The two types of coloring of a claw with the colors 1 and 2 when the content is $(b, 1^{n-b})$.}
\label{fig:two_unicyclic_types}
\end{figure}
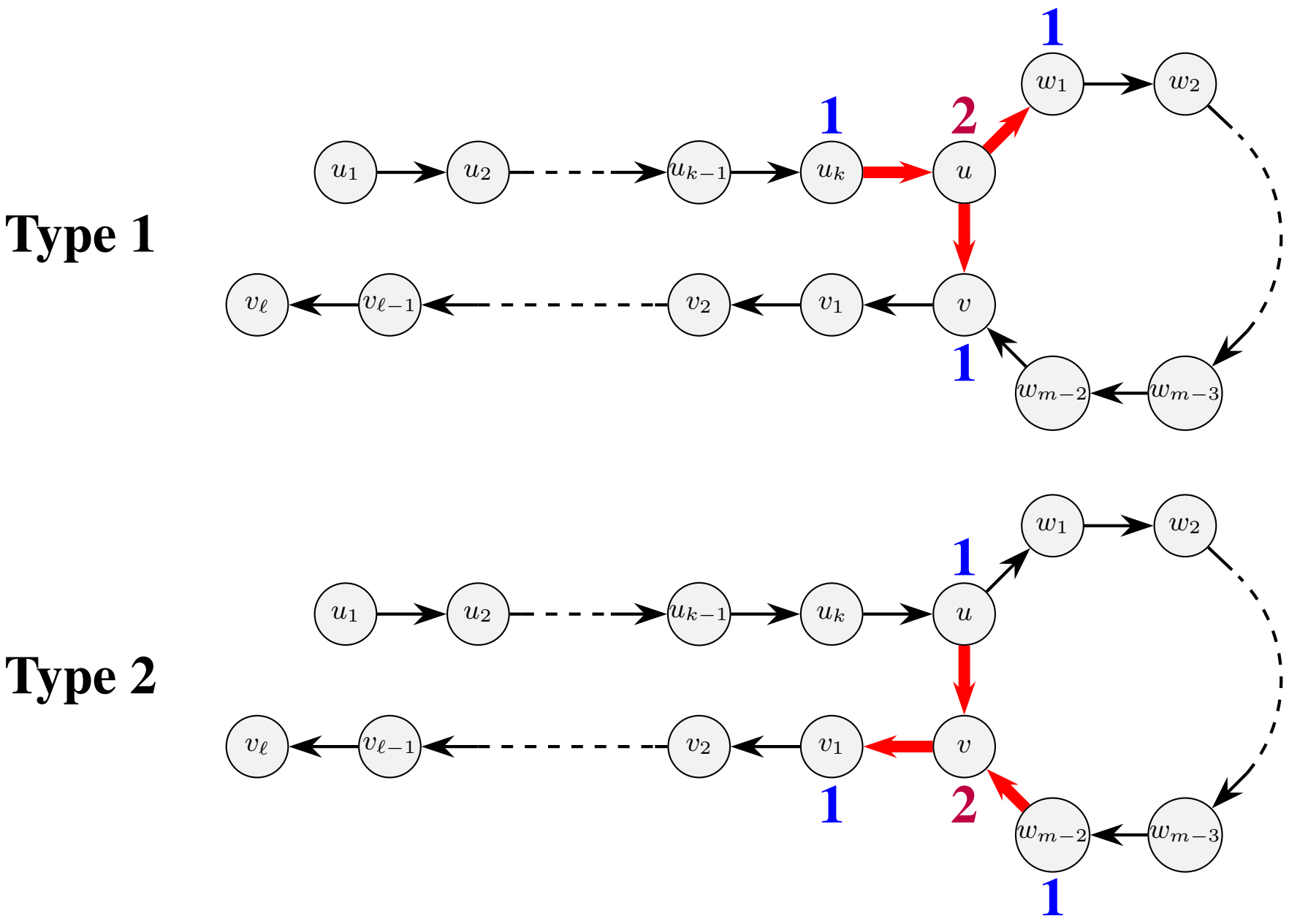

Notice that the edges in the claw of Type 1 have one ascent, whereas those for Type 2 have two ascents.  When we apply $\psi_1$, Type 1 colorings gain one ascent, whereas Type 2 colorings lose one ascent. The rest of this proof will show that these gains and losses do not cancel out. Once this is achieved, we can conclude that the coefficients of $M_{(b,1^{n-b})}$ and $M_{(1,b,1^{n-b-1})}$ differ, so $\G$ is not symmetric. 

As a first, easiest case, suppose that exactly one of $k$ and $\ell$ is zero, meaning only one of Type 1 and Type 2 exists. Taking $b=3$, colorings of this type exist (color the leaves of the claw 1 and its center 2), so no cancellation of the gains or losses of ascents can occur, and $\G$ is not symmetric. From now on, we may assume that $k, \ell \geq 1$. In other words, both Type 1 and Type 2 exist.

We consider only colorings of these two types that use the color 1 the maximum number of times. The larger of the two maxima below will be the desired value $b$ for which the coefficients of $M_{(b, 1^{n-b})}$ and $M_{(1,b, 1^{n-b-1})}$ in $\cqf$ are different. We get the following values for the maximum number of vertices colored~1.
\begin{eqnarray*}
\mbox{Type 1:} & & \left\lfloor\frac{m}{2} \right\rfloor + \left\lfloor\frac{k+1}{2} \right\rfloor + \left\lfloor\frac{\ell}{2} \right\rfloor\\
\mbox{Type 2:} & &  \left\lfloor\frac{m}{2}\right\rfloor + \left\lfloor\frac{k}{2}\right\rfloor + \left\lfloor\frac{\ell+1}{2}\right\rfloor
\end{eqnarray*}

\medskip\smallskip\noindent\textbf{No symmetry when the parities of the leg lengths differ.} We see that these two counts differ if and only if the parities of $k$ and $\ell$ differ.  In this case, only the type attaining the larger count contributes to the coefficient of $M_{(b,1^{n-b})}$. Applying $\psi_1$, the same applies to the coefficients of $M_{(1,b,1^{n-b-1})}$. Therefore, the increase in the number of ascents when applying $\psi_1$ to Type 1 colorings cannot be canceled out by the decrease in the number of ascents when applying $\psi_1$ to Type 2 colorings, since only one of the two types contributes to these coefficients. We conclude that $\G$ is not symmetric when the parities of $k$ and $\ell$ differ.

\medskip\smallskip\noindent\textbf{Starting the main case: leg lengths and cycle length all odd.}
We now move to the case when the parities of $k$ and $\ell$ are the same, and we will need to treat the even and odd cases separately.  We begin with the case when $m$, $k$ and $\ell$ are all odd, with the other cases being similar or slightly easier. Thus $b = \frac{m+k+\ell-1}{2} = \frac{n-1}{2}$.

We remark that, in this case, $b$ is not necessarily the maximum number of times the color $1$ can be used when coloring $\G$, but it is more usefully the maximum for colorings of Type 1 or 2.  For example, if $k=\ell=3$ and $m=5$, then there exists a coloring that has 6 vertices colored 1, even though $b=5$.  The coefficients of $M_{(6, 1^{5})}$ and $M_{(1, 6, 1^{4})}$ in this case are equal, but more usefully we show next that the coefficients of $M_{(5, 1^{6})}$ and $M_{(1, 5, 1^{5})}$ differ.

\medskip\smallskip\noindent\textbf{The maximum and minimum number of ascents.}  We will explicitly compute the maximum (resp. minimum) number of ascents that can exist in a coloring of content $(b,1^{n-b})$ for each of the two types, and the exact number of colorings that give this maximum (resp.\ minimum).  In what follows, in addition to Figure~\ref{fig:two_unicyclic_types}, the reader might find it helpful to consult Example~\ref{ex:acyclic_unicyclic}, including Figure~\ref{fig:acyclic_unicyclic_ex}.

Throughout, we do not count ascents along the claw edges (the bold red edges in Figure~\ref{fig:two_unicyclic_types}), and instead add those later.

\begin{itemize}
\item We first count the number of ascents along the $m$-cycle.    
Recall that the $m$-cycle contains $\frac{m-1}{2}$ vertices colored $1$, and these contribute $\frac{m-3}{2}$ ascents, since all such vertices are followed by an ascent in the cycle, except $v$ in Type 1, and $w_{m-2}$ in Type 2.  In addition, there is one edge in the cycle whose endpoints are colored by numbers greater than 2, which we call a \emph{free edge}.  In fact, there are $\frac{m-3}{2}$ ways to choose the vertices colored 1 on the $m$-cycle. Indeed, deleting the vertex colored 2 from the $m$-cycle leaves a path whose end vertices are colored 1 ($w_1$ and $v$ in Type 1, and $u$ and $w_{m-2}$ in Type 2). Along this path, the color 1 alternates with larger colors except at the free edge, which can lie in any of the $\frac{m-3}{2}$ gaps between consecutive vertices colored 1.  If we let $c=n-b-1$ be the number of vertices not receiving the color 1 or 2, then a free edge contributes an extra ascent in exactly half of the $c!$ ways to apply the colors greater than 2 to the vertices of $\G$ not colored 1 or 2.  From here on, we abbreviate this phenomenon by saying the free edge contributes an extra ascent \emph{half the time}.   So the maximum contribution of ascents from the cycle is $\frac{m-1}{2}$, and the minimum is $\frac{m-3}{2}$, regardless of whether we are in Type 1 or 2.    

\item We next count the number of ascents along the path of length $k$.  We postpone the edge case $k=1$ and assume $k \ge 3$.  In Type 1, the positions of the color 1 are fixed, and we get $\frac{k-1}{2}$ ascents along the path from $u_1$ to $u_k$, regardless of the choices of the path's remaining colors.  In Type 2, we have some freedom in which vertices to color 1, and we have two possibilities.  First, if we apply color 1 to alternate vertices starting with the color 1 at $u$, we get $\frac{k-1}{2}$ ascents.  Second, for any of the other $\frac{k-1}{2}$ choices for the vertices colored 1, we get one free edge because $k\geq 3$, yielding $\frac{k-1}{2}$ ascents half the time, and $\frac{k+1}{2}$ ascents half the time.  

\item We finally count the number of ascents along the path of length $\ell$, again starting with $\ell \ge 3$.  In Type 1, this is similar to Type 2 in the previous paragraph.  Applying the color 1 to alternate vertices starting at $v$, we obtain $\frac{\ell+1}{2}$ ascents.  In the other $\frac{\ell-1}{2}$ Type 1 cases, we have one free edge, and we get $\frac{\ell-1}{2}$ ascents half the time, and $\frac{\ell+1}{2}$ ascents half the time; in particular, $v_\ell$ does not contribute an ascent when it is colored 1.   Type 2 is simpler this time: there is one way to pick the vertices colored 1, and it always yields $\frac{\ell-1}{2}$ ascents.
\end{itemize}

Putting all this together and including the ascents on the claw edges, we get that the maximum number of ascents in $\G$ is as follows.
\begin{align}
\label{eqn:unicyclic_max_ascents1} \mbox{Type 1:\ \ \ } & \frac{m-1}{2} + \frac{k-1}{2} + \frac{\ell+1}{2} + 1 \  = \ \frac{m+k+\ell}{2} + \frac12 \\
\label{eqn:unicyclic_max_ascents2} \mbox{Type 2:\ \ \ } &   \frac{m-1}{2} + \frac{k+1}{2} + \frac{\ell-1}{2} + 2 \  = \ \frac{m+k+\ell}{2} + \frac32 
\end{align}
Similarly, the minimum number of ascents in $\G$ is as follows.
\begin{align*}
\mbox{Type 1:\ \ \ } & \frac{m-3}{2} + \frac{k-1}{2} + \frac{\ell-1}{2} + 1 \  = \ \frac{m+k+\ell}{2} - \frac32 \\
\mbox{Type 2:\ \ \ } &   \frac{m-3}{2} + \frac{k-1}{2} + \frac{\ell-1}{2} + 2 \  = \ \frac{m+k+\ell}{2} - \frac12 
\end{align*}

\medskip\smallskip\noindent\textbf{The frequency of the maximum number of ascents.}
Applying $\psi_1$ will cause the counts in~\eqref{eqn:unicyclic_max_ascents1} and~\eqref{eqn:unicyclic_max_ascents2} to swap places, which bodes well for cancellation of increases and decreases in the ascent numbers. However, let us consider the number of colorings of all the vertices of $\G$ that give these maximum numbers of ascents, referring to our arguments in the three bullet points above. Recall that $c=n-b-1$ is the number of vertices not receiving the color 1 or 2 so, in the formulas below, $c!$ is the number of ways to assign the colors greater than 2 to the graph. The initial factor of $\frac{m-3}{2}\cdot\frac{1}{2}$ in each line arises because there are $\frac{m-3}{2}$ ways to choose the vertices colored 1 on the $m$-cycle, each leaving one free edge on the cycle that is an ascent half the time. For the term $(1+\frac12(\frac{\ell-1}{2}))$, see the argument about the $\ell$-path in the third bullet point above: in Type 1, there is one way to get $\frac{\ell+1}{2}$ ascents that has no free edges, and $\frac{\ell-1}{2}$ ways to get $\frac{\ell+1}{2}$ ascents with a free edge.  The latter ways require the free edge to be an ascent, so we have to include a factor of $\frac12$.  The explanation for the factor $\frac12(\frac{k-1}{2})$ uses similar logic; see Example~\ref{ex:acyclic_unicyclic} below for the case $k=5$. 
\begin{align}
\label{eqn:unicyclic_counts1}
\mbox{Type 1:\ \ \ } & c!\cdot\frac{m-3}{2}\cdot\frac12 \cdot 1 \cdot \left(1 + \frac12\left(\frac{\ell-1}{2}\right)\right) = \frac{(m-3)\,c!}{16}(\ell+3) \\
\mbox{Type 2:\ \ \ } & c!\cdot\frac{m-3}{2}\cdot\frac12  \cdot \frac12\left(\frac{k-1}{2}\right) \cdot 1 = \frac{(m-3)\,c!}{16}(k-1)
\end{align}

For symmetry, we need the contributions of the Type 1 and Type 2 colorings to the coefficient of $M_{(b,1^{n-b})}$ to match their contributions to the coefficient of $M_{(1,b,1^{n-b-1})}$ after applying $\psi_1$.  Let us compare the leading term of these contributions.  For the coefficient of $M_{(b,1^{n-b})}$, the leading term is $\frac{(m-3)\,c!}{16}(k-1)q^{\frac{m+k+\ell}{2} + \frac32}$, which comes from Type 2 colorings.  Applying $\psi_1$, the colorings coming from Type 1 (resp.\ Type 2) each have one more (resp.\ one less) ascent due to the claw edges, whereas all other ascents/descents are preserved when we replace each color 1 by the color 2.  Thus, for the coefficient of $M_{(1,b,1^{n-b-1})}$, the leading term is $\frac{(m-3)\,c!}{16}(\ell+3)q^{\frac{m+k+\ell}{2} + \frac32}$.  Hence for symmetry, we need $k = \ell+4$.  

\medskip\smallskip\noindent\textbf{Comparing the frequency of the minimum number of ascents yields a contradiction.}
We will show a different relationship between $k$ and $\ell$ when we compare the counts in the two types for the minimum number of ascents.  As shown above, in either type, the minimum number of ascents is two fewer than the maximum number.  Again referring to our descriptions of how these numbers arise, we get that the number of colorings of $\G$ that yield these minimums is as follows.
\begin{align}
\mbox{Type 1:\ \ \ } & c!\cdot\frac{m-3}{2}\cdot\frac12 \cdot 1  \cdot \frac12\left(\frac{\ell-1}{2}\right)  = \frac{(m-3)\,c!}{16}(\ell-1) \\
\mbox{Type 2:\ \ \ } & c!\cdot\frac{m-3}{2}\cdot\frac12  \cdot \left(1 + \frac12\left(\frac{k-1}{2}\right)\right) \cdot 1 = \frac{(m-3)\,c!}{16}(k+3)
\label{eqn:unicyclic_counts2}
\end{align}
Again we compare the contributions of the Type 1 and 2 colorings to the coefficients of $M_{(b,1^{n-b})}$ and $M_{(1,b,1^{n-b-1})}$.  Now we consider the lowest power of $q$ from these contributions, which is $\frac{m+k+\ell}{2} - \frac32$.  Similar to the argument above for the highest power of $q$, we conclude that symmetry now requires $k=\ell-4$, which is a contradiction.  We conclude that $\G$ is not symmetric when $k$ and $\ell$ are both odd and at least 3.

\medskip\smallskip\noindent\textbf{Legs of length 1.}
For the edge cases when $k=1$ or $\ell=1$ or both, it suffices to count the number of ascents.  When $k=1$, the count in~\eqref{eqn:unicyclic_max_ascents1} for the maximum number of ascents in Type 1 is still valid.  For the $k$-path in Type 2, because $k=1$, no free edges exist and hence we always get $\frac{k-1}{2}$ ascents.  Thus the maximum number of ascents in both Types 1 and 2 is $\frac{m+k+\ell}{2} + \frac12$.  After applying $\psi_1$, the maximum number of ascents comes from Type 1, where we gain one more ascent as discussed earlier, and hence we get $\frac{m+k+\ell}{2} + \frac32$ ascents, implying $\G$ is not symmetric.    When $\ell=1$, we look at the minimum number of ascents, and the argument is similar: the minimum number of ascents in Type 1 on the $\ell$-path is always $\frac{\ell+1}{2}$, so the minimum number of ascents in both Types 1 and 2 is $\frac{m+k+\ell}{2} - \frac12$.  After applying $\psi_1$, the minimum number of ascents comes from Type 2 and is $\frac{m+k+\ell}{2} - \frac32$, again implying $\G$ is not symmetric.

\medskip\smallskip\noindent\textbf{Even cycle length.}
Next, we note that our enumeration is simpler if $m$ is even.  There is no choice in the vertices colored 1 on the $m$-cycle, which simplifies the computations in two ways.  First, we get $\frac{m}{2}-1$ ascents (again, not counting the claw edges) in both Types 1 and 2, regardless of whether we are counting the minimum or maximum number of ascents.  So, in each type, there is only a difference of one between its maximum and minimum number of ascents.  Second, there are no free edges on the $m$-cycle, so the initial factor $\frac{m-3}{2}\cdot\frac12$ that appears in each of \eqref{eqn:unicyclic_counts1}--\eqref{eqn:unicyclic_counts2}  is replaced by 1.  Everything else remains the same, including the contradiction.  In the edge case $k=1$, the maximum number of ascents for both types before applying $\psi_1$ is $\frac{m+k+\ell}{2}$; in the edge case $\ell=1$, the same is true of the minimum number of ascents. In either case, we conclude that $\G$ is not symmetric in the same way as for odd $m$.

\medskip\smallskip\noindent\textbf{Even leg lengths.}
This leaves the case in which $k$ and $\ell$ are both even, which is similar. The numbers change, but the steps are identical to the argument above, and the contradiction is identical.  The edge case of $k=2$ or $\ell=2$ again has to be treated separately but works the same way.
\end{proof}

\begin{ex}\label{ex:acyclic_unicyclic}
Consider the case $k=m=5$ and $\ell=3$, shown in Figure~\ref{fig:acyclic_unicyclic_ex}.
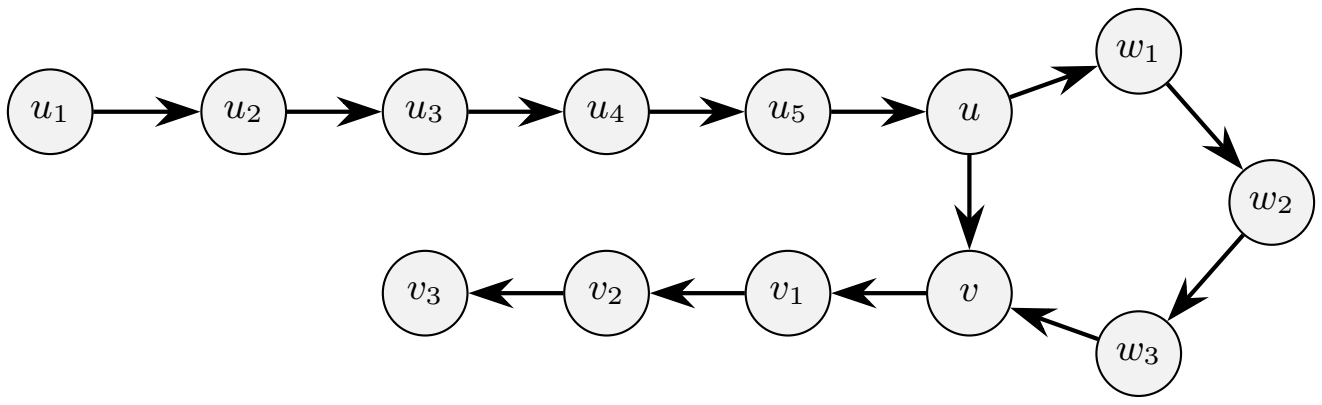
\begin{figure}[htbp]
\begin{tikzpicture}[
  scale=0.8, 
  transform shape, 
  baseline=(current bounding box.center), 
  vertex_style/.style={circle, draw, fill=gray!10, minimum size=0.7cm, inner sep=0pt, font=\scriptsize},
  arrow_style/.style={-{Stealth[length=3.0mm, width=2mm]}, thick}
]
  \node[vertex_style] (v) at (0,0) {$v$};
  \node[vertex_style] (u) at (0,1.5) {$u$};
  \draw[arrow_style] (u) -- (v);
  \node[vertex_style] (u5) at (-1.5,1.5) {$u_5$};
  \node[vertex_style] (u4) at (-3,1.5) {$u_4$};
  \node[vertex_style] (u3) at (-4.5,1.5) {$u_3$};
  \node[vertex_style] (u2) at (-6,1.5) {$u_2$};
  \node[vertex_style] (u1) at (-7.6,1.5) {$u_1$};
  \draw[arrow_style] (u1) -- (u2);
  \draw[arrow_style] (u2) -- (u3);
  \draw[arrow_style] (u3) -- (u4);
  \draw[arrow_style] (u4) -- (u5);
  \draw[arrow_style] (u5) -- (u);
    \node[vertex_style] (v1) at (-1.5,0) {$v_1$};
  \node[vertex_style] (v2) at (-3,0) {$v_2$};
  \node[vertex_style] (v3) at (-4.5,0) {$v_3$};
  \draw[arrow_style] (v) -- (v1);
  \draw[arrow_style] (v1) -- (v2);
  \draw[arrow_style] (v2) -- (v3);
  \node[vertex_style] (w1) at (1.4,2) {$w_1$};
  \node[vertex_style] (w2) at (2.5,0.75) {$w_2$};
  \node[vertex_style] (w3) at (1.4,-0.5) {$w_3$};
  \draw[arrow_style] (u) -- (w1);
  \draw[arrow_style] (w1) -- (w2);
  \draw[arrow_style] (w2) -- (w3);
  \draw[arrow_style] (w3) -- (v);
\end{tikzpicture}
\caption{The oriented graph for Example~\ref{ex:acyclic_unicyclic}.}
\label{fig:acyclic_unicyclic_ex}
\end{figure}

On the 5-cycle, regardless of Type 1 or 2, there are only 2 vertices colored 1, namely the ones shown in Figure~\ref{fig:two_unicyclic_types}.  In each type, there is one free edge, so we can get 1 or 2 ascents along the cycle, not counting the claw edges (bold and red in Figure~\ref{fig:two_unicyclic_types}).

For the 5-path in Type 1, there is just one way to pick the vertices colored 1, and we get 2 ascents (not counting the claw edge).  In Type 2, there are two types of choices.  We can pick $\kappa(u_2) = \kappa(u_4) = 1$ and get 2 ascents.  Or we can pick $\kappa(u_1)=1$ and choose one of $u_3$ and $u_4$ to be colored 1, so $\frac{k-1}{2}$ choices.  With either choice, we have one free edge, so we split our colorings between having 2 or 3 ascents.

For the 3-path in Type 1, one option is to choose $\kappa(v_2) = 1$, giving 2 ascents. The one other option is $\kappa(v_3)=1$, which gives one free edge, so our colorings are split between having 1 or 2 ascents. For Type 2, we must choose $\kappa(v_3)=1$ and get 1 ascent.  

We have $b=6$, $c=6$, and $\frac{m+k+\ell}{2}+\frac32 = 8$.  The contribution for colorings of Type 1 or 2 to the coefficient of $q^8 M_{(6,1^7)}$ is $6!/2 = 360$, compared to the contribution to $q^8 M_{(1,6,1^6)}$, which is $3(6!)/4 = 540$. For the coefficients of $q^5$, we have contributions of 180 versus 720.  This is consistent with $\cqf$, which includes the terms
\[
(10710q^8+45990q^7+44730q^6+9450q^5)M_{(6, 1^7)}+(10890q^8+45450q^7+44550q^6+9990q^5)
M_{(1, 6, 1^6)}.
\]
\end{ex}

\section{Open questions}\label{sec:open_questions}

\subsection{Unit interval graphs} \label{subsec:open_unit_graphs}

As we saw in Section~\ref{sec:first_examples}, oriented unit interval graphs with a natural orientation are symmetric. More generally, any oriented unit interval graph will be symmetric if it has no incoming or outgoing triples by Proposition~\ref{prop:ellzey}, but they are not the only ones.

\begin{figure}[htbp]
\centering
\begin{tikzpicture}[
  xscale=1.65, 
  scale=0.55,
  baseline=(current bounding box.center),
  vertex_style/.style={circle, draw, fill=gray!10, minimum size=0.58cm, inner sep=0pt},
  arrow_style/.style={-{Stealth[length=3.0mm, width=2mm]}, thick, shorten <=2pt, shorten >=2pt}
]

\node[vertex_style] (v) at (0,0) {$v$};

\node[vertex_style] (a1) at (-3.6,  2.2) {$a_1$};
\node[vertex_style] (a2) at (-3.6, -2.2) {$a_2$};
\node[vertex_style] (a4) at (-1.5,  3.1) {$a_4$};
\node[vertex_style] (a3) at (-1.5, -3.1) {$a_3$};

\path[arrow_style] (v)  edge (a1);
\path[arrow_style] (v)  edge (a2);

\path[arrow_style] (a4) edge (v);
\path[arrow_style] (a3) edge (v);

\path[arrow_style] (a1) edge (a2);
\path[arrow_style] (a3) edge (a4);

\path[arrow_style] (a4) edge (a1);
\path[arrow_style] (a2) edge (a3);

\path[arrow_style] (a1) edge (a3);
\path[arrow_style] (a2) edge (a4);

\node[vertex_style] (b1) at ( 3.6,  2.2) {$b_1$};
\node[vertex_style] (b2) at ( 3.6, -2.2) {$b_2$};
\node[vertex_style] (b4) at ( 1.5,  3.1) {$b_4$};
\node[vertex_style] (b3) at ( 1.5, -3.1) {$b_3$};

\path[arrow_style] (v)  edge (b1);
\path[arrow_style] (v)  edge (b2);

\path[arrow_style] (b4) edge (v);
\path[arrow_style] (b3) edge (v);

\path[arrow_style] (b1) edge (b2);
\path[arrow_style] (b3) edge (b4);

\path[arrow_style] (b4) edge (b1);
\path[arrow_style] (b2) edge (b3);

\path[arrow_style] (b1) edge (b3);
\path[arrow_style] (b2) edge (b4);

\end{tikzpicture}
\caption{A symmetric graph that is not a ski resort but whose underlying undirected graph is a unit interval graph.}
\label{fig:two-K5-glued}
\end{figure}
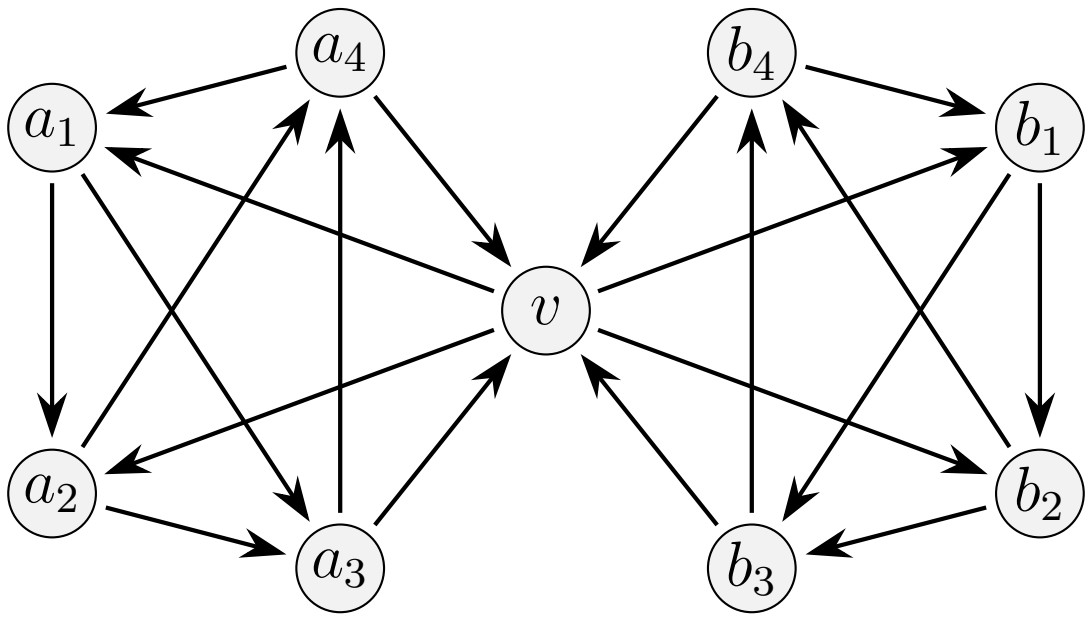

Consider the graph in Figure~\ref{fig:two-K5-glued}, obtained by gluing two copies of $K_5$ at a single vertex, and oriented so that it is an Eulerian digraph, that is, $\dout{v}=\din{v}$ for all vertices $v\in V(\G)$. This graph is symmetric, but is \emph{not} a ski resort.

This motivates the following question.

\begin{question}\label{quest:unit-interval}
Which orientations of a unit interval graph are symmetric?
\end{question}

This question has been resolved for the unit interval graph $G_\mathcal{C}$ on $n$ vertices, where $\mathcal{C}=\{ [1,2],[2,3],\ldots ,[n-1,n]\}$, namely the path graph $P_n$. In this case, \cite{AAESvWW25} proved that the \emph{only} orientations of
$P_n$ yielding a symmetric CQF are the two directed paths,
$1\to 2\to\cdots\to n$ and $1\leftarrow 2\leftarrow\cdots\leftarrow n$.

\subsection{Symmetry under vertex deletion}\label{subsec:open_vertex}

It is also natural to ask whether symmetry is preserved when an extremal vertex is removed.

\begin{question}\label{quest:source-removal-from-symmetric}
Suppose $\G$ is a symmetric graph with $v\in V(\G)$. If $v$ is a source or a sink, then is the graph $\G-v$ also symmetric?
\end{question}

We have verified that the answer to Question~\ref{quest:source-removal-from-symmetric} is ``yes'' when $\G$ has at most 8 vertices. 

\section*{Acknowledgments}\label{sec:ack}
Google Gemini 3 was lightly used for some figure generation.  All writing and new results presented in this paper are the authors' own.

Computations were performed using SageMath \cite{sagemath} on computing infrastructure supported by the National Science Foundation under Grant No.\ 1659397. The second and fourth authors were supported in part by the Natural Sciences and Engineering Research Council of Canada.  Part of this work was performed while the third author was on sabbatical at Queen Mary University of London, and he thanks the School of Mathematical Sciences for its hospitality.

\bibliographystyle{alpha}
\bibliography{biblio}

\end{document}